\documentclass[11pt,a4paper]{amsart}
\usepackage[a4paper,margin=26mm]{geometry}
\usepackage[T1]{fontenc}
\usepackage{lmodern,amsmath,amssymb,amsthm,enumitem,xcolor,booktabs,tikz}
\usetikzlibrary{arrows.meta}
\usepackage[colorlinks=true,linkcolor=blue!45!black,citecolor=blue!45!black,urlcolor=blue!45!black]{hyperref}
\definecolor{rd}{HTML}{B53734}
\definecolor{bl}{HTML}{1669A1}
\newtheorem{theorem}{Theorem}[section]
\newtheorem{lemma}[theorem]{Lemma}
\newtheorem{corollary}[theorem]{Corollary}
\newtheorem{proposition}[theorem]{Proposition}
\newtheorem{observation}[theorem]{Observation}
\theoremstyle{definition}
\newtheorem{definition}[theorem]{Definition}

\newtheorem{remark}[theorem]{Remark}
\numberwithin{equation}{section}
\newcommand{\T}{\mathcal T}

\newcommand{\F}{\mathbb F}
\newcommand{\rt}{\varnothing}
\newcommand{\gen}[1]{\langle #1\rangle}
\newcommand{\Fin}{\mathrm{Fin}}
\newcommand{\Amen}{\mathrm{Amen}}
\setlist[enumerate]{leftmargin=2.6em,itemsep=.25em,topsep=.35em}
\setlist[itemize]{leftmargin=2.4em,itemsep=.25em,topsep=.35em}

\begin{document}

\title[The range of Tarski numbers]{Every integer at least four\\ is the Tarski number of a group}
\author{Gili Golan}
\date{1 January 2027}
\hypersetup{pdftitle={Every integer at least four is the Tarski number of a group},pdfauthor={Gili Golan}}

\begin{abstract}
The Tarski number of a non-amenable group is the least number of pieces in a
paradoxical decomposition of the group; the Tarski number of an amenable
group is $\infty$. The Tarski number measures how far a group is from
being amenable. It is at least $4$, and it is equal to $4$ exactly when the
group contains a non-abelian free subgroup. It was known that there are
non-amenable groups with arbitrarily large Tarski numbers, but until now
the only
integers known to be Tarski numbers of groups were $4$, $5$ and $6$. We
prove that every integer $n\ge4$ is the Tarski number of a finitely
generated group. For $n\ge6$ the group can be taken to be a torsion group.
\end{abstract}

\maketitle

\section{Introduction}\label{sec:intro}

Amenable groups were introduced by von Neumann \cite{vN} in order to
explain the Banach--Tarski paradox. A group is amenable if it has a
finitely additive probability measure which is defined on all subsets and
is invariant under translations. Clearly, such a measure does not exist if
the group can be cut into finitely many pieces from which two copies of the
group can be assembled. Recall that a \emph{paradoxical decomposition} of a
group $G$ consists of positive integers $k$ and $l$, pairwise disjoint
subsets $P_1,\dots,P_k,Q_1,\dots,Q_l$ of $G$ and elements
$g_1,\dots,g_k,h_1,\dots,h_l$ of $G$ such that
\begin{equation}\label{eq:pd}
     G=\bigcup_{i=1}^{k}P_ig_i=\bigcup_{j=1}^{l}Q_jh_j .
\end{equation}
By a theorem of Tarski, a group admits a paradoxical decomposition if and
only if it is not amenable (see \cite{TW} or \cite[Chapter~4]{CC1}).

The \emph{Tarski number} $\T(G)$ of a non-amenable group $G$ is the least
number $k+l$ of pieces $P_i,Q_j$ in a paradoxical decomposition of $G$.
In a common variation of the definition the pieces are required to cover
$G$, and each of the two unions in \eqref{eq:pd} is required to be
disjoint; this does not change the least number of pieces
\cite[Appendix~A]{EGS}. For an amenable
group $G$ we set $\T(G)=\infty$, as in \cite[Definition~18]{CSGH}. Thus the Tarski number
measures how far a group is from being amenable: the fewer pieces a
paradoxical decomposition needs, the further the group is from being
amenable. This is consistent with the fact that subgroups and quotients of
amenable groups are amenable: if $H$ is a subgroup or a quotient of a group
$G$ then $\T(H)\ge\T(G)$ (see \cite[Theorems~5.8.13 and~5.8.16]{Sa}). The
least number of pieces was studied early on, for the Banach--Tarski paradox
itself: Robinson proved in 1947 that it is five for the ball and four for
the sphere \cite{Ro}.

In every paradoxical decomposition $k\ge2$ and $l\ge2$, so the Tarski
number of a group is at least $4$. By a theorem of J\'onsson and Dekker, it
is equal to $4$ if and only if the group contains a non-abelian free
subgroup (see \cite[Theorem~5.8.38]{Sa}). So the groups with non-abelian
free subgroups are at one end, with Tarski number $4$, and the amenable
groups are at the other end, with Tarski number $\infty$. The question
whether there is anything between the two ends is the von Neumann--Day
problem \cite{Da}: does every non-amenable group contain a non-abelian free
subgroup? This problem was open until 1980, when Ol'shanskii constructed
the first non-amenable groups without non-abelian free subgroups \cite{Ol}.
Soon afterwards Adyan proved that the free Burnside groups with at least
two generators and odd exponent at least $665$ are not amenable \cite{Ad}.
So there are groups whose Tarski number is finite and greater than $4$,
but these results do not show what their Tarski numbers are.

Tarski numbers were studied in \cite{CSGH} by Ceccherini-Silberstein,
Grigorchuk and de la Harpe; see also \cite[Chapter~4]{CC2}. They asked
whether there is a group with Tarski number $5$, whether there is a group
with Tarski number $6$ and, more generally, which integers are Tarski
numbers of groups \cite[Question~22]{CSGH}. They proved that the Tarski
number of a non-amenable torsion group is at least $6$
\cite[Proposition~21]{CSGH}, and that the Tarski number of a free Burnside
group with at least two generators and odd exponent at least $665$ is
between $6$ and $14$ \cite[Theorem~61]{CSGH}. Later Lodha proved that the
Tarski numbers of the non-amenable groups of piecewise projective
homeomorphisms of Monod \cite{Mo} and of Lodha and Moore \cite{LM} are at
most $25$ \cite{Lo}. All these results are bounds, and for more than thirty
years after the examples of Ol'shanskii no integer greater than $4$ was
known to be the Tarski number of a group.

It was not even known whether the set of Tarski numbers is infinite. This
was asked by Ozawa and answered by Sapir \cite{OS}. Ozawa observed that
$\T(G)\ge m+3$ for a non-amenable group $G$ in which all subgroups with $m$
generators are amenable, and Sapir observed that, by results of Ershov
\cite{Er} and of Ershov and Jaikin-Zapirain \cite{EJ} on
Golod--Shafarevich groups, for every $m$ there are non-amenable groups in
which all subgroups with $m$ generators are finite. So there are
non-amenable groups with arbitrarily large Tarski numbers. In \cite{EGS}, Ershov, Sapir
and the author showed that this holds already for groups with two
generators, and that for every sufficiently large $n$ there is a group
whose Tarski number is between $n$ and $2n$
\cite[Theorem~2 and Corollary~1.8]{EGS}. In the same paper Ershov, Sapir and the author
constructed the first non-amenable groups without non-abelian free subgroups
whose Tarski numbers were determined. These groups have Tarski numbers
$5$ and $6$ \cite[Theorems~3 and~B.2]{EGS}. So infinitely many integers are Tarski numbers of
groups, but until now the only integers known to be Tarski numbers of
groups were $4$, $5$ and $6$.

Paradoxical decompositions are defined in the same way for an action of a
group on a set, and more generally for pseudogroups of transformations
\cite{CSGH}. The Tarski number of an action is again the least number of
pieces, and the Tarski number of a group is the Tarski number of its action
on itself by right multiplication. For actions the set of Tarski numbers is
known: every integer $n\ge4$ is the Tarski number of a faithful transitive
action of a finitely generated free group \cite[Theorem~1]{Go}. Actions
give much more flexibility than groups, and for groups the question
remained open.

In this paper we answer it.

\begin{theorem}\label{thm:all}
Every integer $n\ge4$ is the Tarski number of a finitely generated group.
\end{theorem}

For $n=4$ the group in Theorem~\ref{thm:all} is a free group, and for
$n=5$ it is one of the groups of \cite[Theorem~B.2(2)]{EGS}. For $n\ge6$ the
groups are given by the following theorem.

\begin{theorem}\label{thm:main}
For every integer $n\ge6$ there is a finitely generated group $G_n$ such
that the following hold.
\begin{enumerate}[label=\textup{(\arabic*)}]
\item\label{it:G} $\T(G_n)=n$.
\item\label{it:fin} Every $\lfloor n/2\rfloor-2$ elements of $G_n$ generate
a finite $2$-group.
\item\label{it:res} $G_n$ is residually a finite $2$-group.
\end{enumerate}
\end{theorem}

By \ref{it:fin}, every element of $G_n$ has order a power of $2$. So every
integer $n\ge6$ is the Tarski number of a $2$-group; recall that the
Tarski number of a torsion group is at least $6$.

The groups $G_n$ also answer a question from \cite{EGS}. For $m\ge1$ let
$\Fin_m$ be the class of all groups in which every subgroup with $m$
generators is finite, and let $\Amen_m$ be the class of all groups in which
every subgroup with $m$ generators is amenable. A non-amenable group in
$\Amen_m$ has Tarski number at least $m+3$, and a non-amenable group in
$\Fin_m$ has Tarski number at least $2m+4$ \cite[Corollary~4.2]{EGS}.
Problem~5.6 of \cite{EGS} asks, for every $m$, for the least Tarski number
of a non-amenable group in $\Amen_m$ and for the least Tarski number of a
non-amenable group in $\Fin_m$. For $\Fin_1$, the class of
torsion groups, it is $6$ \cite[Theorem~B.2(1)]{EGS}; already for $m=2$ it was
not known. By \ref{it:fin}, the group $G_{2m+4}$ belongs to $\Fin_m$. So
for every $m\ge1$ the least Tarski number of a non-amenable group in
$\Fin_m$ is $2m+4$.

The groups $G_n$ also answer a question about Tarski half numbers. We say
that a paradoxical decomposition as in \eqref{eq:pd} has $k$ pieces on one
side and $l$ pieces on the other. The \emph{Tarski half number} of a
non-amenable group $G$ is the least number of pieces on one side of a
paradoxical decomposition of $G$. It is at least $2$ and at most
$\T(G)/2$. A non-amenable group in $\Fin_m$ has Tarski half number at
least $m+2$, so Tarski half numbers can be arbitrarily large, and it was
asked in \cite[Section~5.3.2]{EGS} which integers are Tarski half numbers
of groups. By \ref{it:fin}, the group $G_n$ belongs to
$\Fin_{\lfloor n/2\rfloor-2}$, so its Tarski half number is at least
$\lfloor n/2\rfloor$. Since $\T(G_n)=n$, it is equal to
$\lfloor n/2\rfloor$. A non-abelian free group has Tarski half number $2$.
So every integer $h\ge2$ is the Tarski half number of a finitely generated
group.

Other invariants measure the non-amenability of a group from different
points of view. Let $G$ be a nontrivial group with a finite generating
set $S$. Consider the undirected Cayley graph with generating set
$(S\cup S^{-1})\setminus\{1\}$ and the simple random walk on this graph.
We use the isoperimetric constant defined as the infimum of
$|\partial A|/|A|$ over all finite non-empty subsets $A$ of $G$, where
$\partial A$ consists of the vertices in $A$ with a neighbour outside $A$.
By a theorem of Kesten, $G$ is amenable if and only if the spectral
radius of the walk is equal to $1$ \cite{Ke1,Ke2}, and by a theorem of
F\o lner, $G$ is amenable if and only if the isoperimetric constant is
equal to $0$ \cite{Fo}. For a fixed number of generators, the spectral
radius is close to $1$ if and only if the isoperimetric constant is
close to $0$. Indeed, the number of edges leaving $A$ lies between
$|\partial A|$ and $2|S|\,|\partial A|$, so this follows from the
Cheeger inequalities for the edge boundary \cite[Theorem~6.7]{LP}.

These numbers are related to the Tarski number in one direction only. If
$G$ is not amenable and $S$ has $m$ elements, then $\T(G)$ is bounded from
above by a number which depends only on $m$ and on the spectral radius with
respect to $S$ \cite[Lemma~50 and the proof of Theorem~56(ii)]{CSGH}. So a group which is far from
amenable in the sense of the random walk, for some generating set, has a
small Tarski number. There are groups with two generators and Tarski
number $4$ whose spectral radius is arbitrarily close to $1$, and
hence whose isoperimetric constant is arbitrarily close to $0$ (see
the discussion following \cite[Corollary~1.7]{EGS}).

For a non-amenable group, the spectral radius and the isoperimetric
constant depend on the generating set $S$, and the Tarski number depends
only on the group. The authors of \cite{ABL} considered the infimum of
the isoperimetric constant over all finite generating sets. A group in
which this infimum is positive is called uniformly non-amenable.
A group with Tarski number $4$ need not be uniformly non-amenable.
For example, the Baumslag--Solitar group $BS(2,3)$ contains a
non-abelian free subgroup and is not uniformly non-amenable \cite{ABL}.
On the other hand, free Burnside groups of rank at least two and
sufficiently large odd exponent are uniformly non-amenable \cite{ABL},
and their Tarski numbers are at least $6$.

We construct $G_n$ as a group of linear transformations of a space
of binary labellings of a rooted tree. Following Golod \cite{Gol,GolICM},
we force certain subgroups to be finite by requiring sufficiently long
products of linear maps to vanish on this space. This is the main idea
of the lower bound. The length of these products is at our disposal. By
taking them long enough, we make the space large enough to verify
Hall's criterion for two prescribed sets of translating elements. We
verify it by comparing dimensions, as in the proof of the
Golod--Shafarevich inequality \cite{GS}.

The paper is organized as follows. In Section~\ref{sec:pairs} we recall
paradoxical pairs and Hall's criterion, and we prove a strict form of
Hall's inequality. In Section~\ref{sec:tree} we define the group $G_n$. The
lower bound for its Tarski number is proved in Section~\ref{sec:lower}, and
the upper bound is proved in Sections~\ref{sec:failure}--\ref{sec:count}.
In Section~\ref{sec:further} we announce some further results.

\subsection*{Acknowledgments}
The author was partially supported by the Israel Science Foundation (grant
No.~2275/24). The author discussed the problem and some of her earlier
ideas with several models of ChatGPT (OpenAI). GPT-6.3 Astra solved
the problem. The author substantially simplified and revised the proof
in conversations with GPT-6.3 Astra and Claude Fable 5.2 (Anthropic).

\section{Paradoxical decompositions and paradoxical pairs}\label{sec:pairs}

Let $G$ be a group. For subsets $A,B$ of $G$ we write
$AB=\{ab:a\in A,\ b\in B\}$ and $A^{-1}=\{a^{-1}:a\in A\}$, and we write
$Ag$ for $A\{g\}$. The subgroup generated by a subset $S$ is denoted by
$\gen S$.

Let $\mathcal D$ be a paradoxical decomposition of $G$. So $\mathcal D$
consists of pairwise disjoint subsets $P_1,\dots,P_k,Q_1,\dots,Q_l$ of $G$,
the \emph{pieces} of $\mathcal D$, and of elements
$g_1,\dots,g_k,h_1,\dots,h_l$ of $G$ such that
$G=\bigcup_i P_ig_i=\bigcup_j Q_jh_j$. The \emph{translating sets} of
$\mathcal D$ are $S_1=\{g_1,\dots,g_k\}$ and $S_2=\{h_1,\dots,h_l\}$. For a
non-amenable group $G$, the Tarski number $\T(G)$ is the least value of
$|S_1|+|S_2|$ over all paradoxical decompositions of $G$. Indeed, pieces
with the same translating element can be united, so we can assume that
$g_1,\dots,g_k$ are different and that $h_1,\dots,h_l$ are different.

A paradoxical decomposition can be translated on the right: if
$s_1,s_2\in G$, then the pieces of $\mathcal D$ with the elements
$g_1s_1,\dots,g_ks_1,h_1s_2,\dots,h_ls_2$ form a paradoxical decomposition
of $G$, because $Gs_1=Gs_2=G$. Its translating sets are $S_1s_1$ and
$S_2s_2$. So we can always assume that $1\in S_1\cap S_2$
\cite[Remark~2.2]{EGS}, and in the definition of the Tarski number it is
enough to consider the paradoxical decompositions with this property.

\subsection{The arrows}

A \emph{red arrow} of $\mathcal D$ is a pair $(p,pg_i)$ where $p\in P_i$,
and a \emph{blue arrow} of $\mathcal D$ is a pair $(q,qh_j)$ where
$q\in Q_j$. The first element of the pair is the \emph{start} of the arrow
and the second element is its \emph{end}.

\begin{observation}\label{obs:arrows}
Let $\mathcal D$ be a paradoxical decomposition of $G$ with pieces
$P_1,\dots,P_k,Q_1,\dots,Q_l$, elements $g_1,\dots,g_k,h_1,\dots,h_l$ and
translating sets $S_1,S_2$.
\begin{enumerate}[label=\textup{(\alph*)}]
\item\label{a} Every element of $G$ is the start of at most one arrow of
$\mathcal D$, because the pieces of $\mathcal D$ are pairwise disjoint.
\item\label{b} Every element of $G$ is the end of a red arrow of
$\mathcal D$ and of a blue arrow of $\mathcal D$, because
$G=\bigcup_i P_ig_i=\bigcup_j Q_jh_j$.
\item\label{c} The start of a red arrow of $\mathcal D$ which ends at $y$
belongs to $yS_1^{-1}$, and the start of a blue arrow of $\mathcal D$ which
ends at $y$ belongs to $yS_2^{-1}$.
\end{enumerate}
\end{observation}

A paradoxical decomposition can also be translated on the left.

\begin{lemma}\label{lem:left}
Let $\mathcal D$ be a paradoxical decomposition of $G$ with pieces
$P_1,\dots,P_k,Q_1,\dots,Q_l$, elements $g_1,\dots,g_k,h_1,\dots,h_l$ and
translating sets $S_1,S_2$.
\begin{enumerate}[label=\textup{(\arabic*)}]
\item\label{tr2} Let $x\in G$. The sets $xP_1,\dots,xP_k,xQ_1,\dots,xQ_l$,
with the elements $g_1,\dots,g_k,h_1,\dots,h_l$, form a paradoxical
decomposition of $G$ with translating sets $S_1,S_2$. We denote it by
$x\mathcal D$.
\item\label{tr3} If $(p,pg)$ is a red arrow of $\mathcal D$ and $z\in G$,
then $(z,zg)$ is a red arrow of $zp^{-1}\mathcal D$. If $(q,qh)$ is a blue
arrow of $\mathcal D$ and $z\in G$, then $(z,zh)$ is a blue arrow of
$zq^{-1}\mathcal D$.
\end{enumerate}
\end{lemma}

\begin{proof}
\ref{tr2} holds because multiplication by $x$ on the left is a bijection of
$G$ which commutes with multiplication by $g_i$ or by $h_j$ on the right.

\ref{tr3} Let $(p,pg)$ be a red arrow of $\mathcal D$. Then $p\in P_i$ and
$g=g_i$ for some $i$. Let $x=zp^{-1}$. Then $z=xp\in xP_i$, so $(z,zg_i)$
is a red arrow of $x\mathcal D$. The proof for a blue arrow is the same.
\end{proof}

\begin{lemma}[{see \cite[Lemma~2.5]{EGS}}]\label{lem:weak}
Let $\mathcal D$ be a paradoxical decomposition of $G$ with translating
sets $S_1,S_2$. Let $A$ and $B$ be finite subsets of $G$ and let
$Z=AS_1^{-1}\cup BS_2^{-1}$. Then $Z$ contains at least $|A|+|B|$ different
elements: $|A|$ elements which are starts of red arrows of $\mathcal D$
which end in $A$, and $|B|$ other elements which are starts of blue arrows
of $\mathcal D$ which end in $B$. In particular, $|Z|\ge|A|+|B|$.
\end{lemma}

\begin{proof}
By Observation~\ref{obs:arrows}\ref{b}, for every $a\in A$ we can choose a
red arrow of $\mathcal D$ which ends at $a$, and for every $b\in B$ a blue
arrow of $\mathcal D$ which ends at $b$. These are $|A|+|B|$ different
arrows. By Observation~\ref{obs:arrows}\ref{c} their starts belong to $Z$,
and by Observation~\ref{obs:arrows}\ref{a} their starts are different.
\end{proof}

\begin{lemma}\label{lem:strict}
Let $\mathcal D$ be a paradoxical decomposition of $G$ with translating
sets $S_1,S_2$. Let $A$ and $B$ be finite subsets of $G$ which are not both
empty, and let $Z=AS_1^{-1}\cup BS_2^{-1}$. Then $|Z|>|A|+|B|$.
\end{lemma}

\begin{figure}[ht]
\centering
\begin{tikzpicture}[scale=.85,
 pt/.style={circle,draw=black!70,fill=white,minimum size=17pt,inner sep=0pt,font=\small},
 ar/.style={-{Stealth[length=2.2mm]},line width=1pt}]
\draw[rounded corners=7pt,black!45] (-.6,-1.6) rectangle (.6,2.6);
\node at (0,2.95) {$Z$};
\draw[rounded corners=7pt,rd!70] (3.4,.5) rectangle (4.6,2.6);
\node[text=rd] at (4.95,1.55) {$A$};
\draw[rounded corners=7pt,bl!70] (3.4,-.6) rectangle (4.6,.4);
\node[text=bl] at (4.95,-.1) {$B$};
\node[pt] (z1) at (0,2) {}; \node[pt] (z2) at (0,1) {}; \node[pt] (z3) at (0,-.1) {};
\node[pt,line width=1.2pt] (z) at (0,-1.1) {$z$};
\node[pt,draw=rd] (a1) at (4,2) {}; \node[pt,draw=rd] (a2) at (4,1) {};
\node[pt,draw=bl] (b1) at (4,-.1) {};
\node[pt,draw=rd] (zg) at (4,-1.6) {$zg$};
\draw[ar,rd] (z1)--(a1); \draw[ar,rd] (z2)--(a2); \draw[ar,bl] (z3)--(b1);
\draw[ar,rd] (z)--node[below,font=\small]{$g$} (zg);
\node[font=\small,text=rd] at (5.35,-1.6) {$\notin A$};
\end{tikzpicture}
\caption{The arrows of $\mathcal E=zp^{-1}\mathcal D$ in the proof of
Lemma~\ref{lem:strict}. The only arrow of $\mathcal E$ which starts at $z$
is red and does not end in $A$.}
\label{fig:spare}
\end{figure}
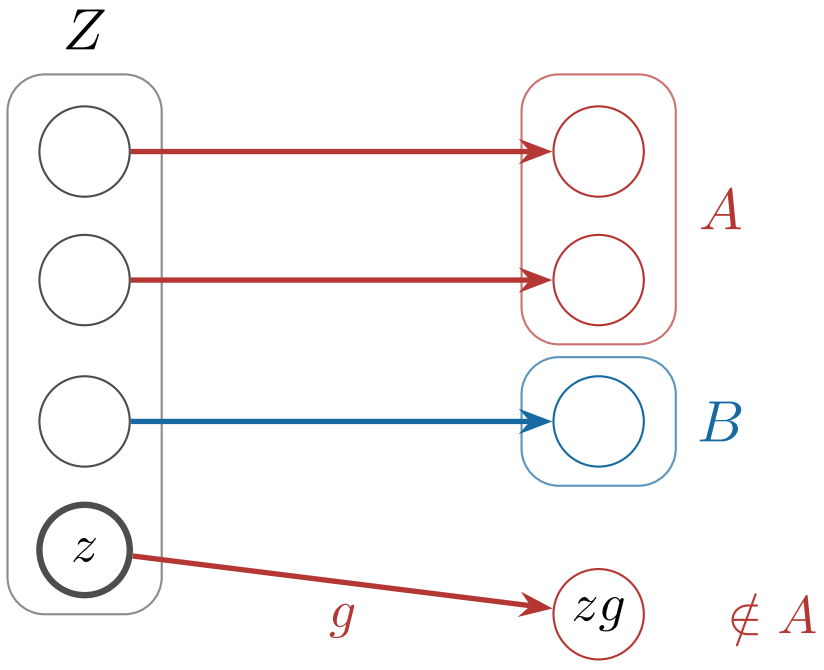

\begin{proof}
The sets $A$ and $B$ are not both empty, and the statement is symmetric in
the two colours. So we may assume without loss of generality that $B$ is
not empty. By Lemma~\ref{lem:weak}, $|Z|\ge|A|+|B|>|A|$. By
Observation~\ref{obs:arrows}\ref{b},
$\mathcal D$ has a red arrow $(p,pg)$, for some $p\in G$ and $g\in S_1$. Since $|Zg|=|Z|>|A|$, there is
$z\in Z$ such that $zg\notin A$. Let $\mathcal E=zp^{-1}\mathcal D$. By
Lemma~\ref{lem:left}, $\mathcal E$ is a paradoxical
decomposition of $G$ with translating sets $S_1,S_2$, and $(z,zg)$ is a red
arrow of $\mathcal E$. By Observation~\ref{obs:arrows}\ref{a}, it is the only arrow of $\mathcal E$ which starts
at $z$. Since $zg\notin A$, the element $z$ is not the start of a red arrow
of $\mathcal E$ which ends in $A$, and it is not the start of a blue arrow
of $\mathcal E$. By Lemma~\ref{lem:weak} for the decomposition
$\mathcal E$, the set $Z$ contains $|A|+|B|$ different elements, each of
which is the start of a red arrow of $\mathcal E$ which ends in $A$ or of a
blue arrow of $\mathcal E$ which ends in $B$. The element $z$ of $Z$ is not
one of them. Hence $|Z|\ge|A|+|B|+1$.
\end{proof}

\begin{corollary}[{\cite[Lemma~4.1(b)]{EGS}}]\label{cor:infinite}
Let $\mathcal D$ be a paradoxical decomposition of $G$ with translating
sets $S_1,S_2$. Then the subgroups $\gen{S_1}$ and $\gen{S_2}$ are
infinite.
\end{corollary}

\begin{proof}
Suppose that $H=\gen{S_1}$ is finite. Let $A=H$ and let $B$ be empty. Then
$AS_1^{-1}\cup BS_2^{-1}=HS_1^{-1}=H$, so
$|AS_1^{-1}\cup BS_2^{-1}|=|A|+|B|$, which contradicts
Lemma~\ref{lem:strict}. The proof for $\gen{S_2}$ is the same.
\end{proof}

\subsection{Hall's criterion}

The following criterion is a consequence of Hall's marriage theorem
\cite{Ha}. We state it as in \cite{EGS}.

\begin{proposition}[{\cite[Lemma~2.5 and Theorem~2.6]{EGS}}]\label{prop:hallsets}
Let $S_1$ and $S_2$ be finite non-empty subsets of $G$. Then $G$ has a
paradoxical decomposition with translating sets $S_1,S_2$ if and only if
\[
     |AS_1^{-1}\cup BS_2^{-1}|\ge|A|+|B|
     \qquad\text{for all finite subsets } A,B \text{ of } G .
\]
\end{proposition}

If there is such a decomposition, the inequality holds by
Lemma~\ref{lem:weak}. Conversely, if the inequality holds, then by Hall's
marriage theorem there are elements $p_y\in yS_1^{-1}$ and
$q_y\in yS_2^{-1}$, for all $y\in G$, which are all different, and one
takes them as the starts of the red arrow and of the blue arrow which end
at $y$.

\subsection{Paradoxical pairs}

In the rest of the paper it is convenient to work with the sets
$S_1^{-1}$ and $S_2^{-1}$ instead of the translating sets $S_1$ and $S_2$.
For this we use the following terminology.

\begin{definition}\label{def:pair}
Let $D_1$ and $D_2$ be finite non-empty subsets of $G$. The pair
$(D_1,D_2)$ is a \emph{paradoxical pair} for $G$ if $G$ has a paradoxical
decomposition with translating sets $D_1^{-1}$ and $D_2^{-1}$. A paradoxical
pair $(D_1,D_2)$ is \emph{normalized} if $1\in D_1\cap D_2$.
\end{definition}

\begin{proposition}\label{prop:pairs}
Let $D_1$ and $D_2$ be finite non-empty subsets of $G$.
\begin{enumerate}[label=\textup{(\arabic*)}]
\item\label{pp1} The pair $(D_1,D_2)$ is a paradoxical pair for $G$ if and
only if $|AD_1\cup BD_2|\ge|A|+|B|$ for all finite subsets $A,B$ of $G$.
\item\label{pp2} If $(D_1,D_2)$ is a paradoxical pair for $G$, then
$|AD_1\cup BD_2|>|A|+|B|$ for all finite subsets $A,B$ of $G$ which are not
both empty, and the subgroups $\gen{D_1}$ and $\gen{D_2}$ are infinite.
\item\label{pp3} If $G$ is not amenable, then $\T(G)$ is the least value of
$|D_1|+|D_2|$ over all normalized paradoxical pairs $(D_1,D_2)$ for $G$.
\end{enumerate}
\end{proposition}

\begin{proof}
Part \ref{pp1} is Proposition~\ref{prop:hallsets}. Part \ref{pp2} is
Lemma~\ref{lem:strict} together with Corollary~\ref{cor:infinite}. Part
\ref{pp3} follows from the translation on the right which was described at
the beginning of this section.
\end{proof}

\section{The tree and the group}\label{sec:tree}

Let $n\ge6$ be an integer. We write $n=m+M+2$, where $m\ge2$ and $M=m$ if
$n$ is even, and $M=m+1$ if $n$ is odd. Let $J=\{1,\dots,m\}$ if $n$ is
even and $J=\{0,1,\dots,m\}$ if $n$ is odd, so that $|J|=M$. In this
section we define a group $G=G_n$, which depends also on an integer $N$.
In Sections~\ref{sec:lower}--\ref{sec:count} we prove that its Tarski
number is $n$ if $N$ is large enough.

\subsection{Labellings}

The \emph{letters} are the $m+M$ symbols $x_1,\dots,x_m$ and $y_j$, where
$j\in J$. Let $\mathcal V$ be the set of all finite words in the letters.
We consider the infinite rooted $(m+M)$-ary tree with the set of vertices
$\mathcal V$; the root is the empty word $\rt$, and the children of a
vertex $v$ are the words $vs$, where $s$ is a letter. A \emph{labelling} is a function
$c\colon\mathcal V\to\F_2$ such that $c(v)\ne0$ only for finitely many
vertices $v$. The labellings form a vector space $\mathcal L$ over $\F_2$.
For an integer $d\ge0$ we denote by $\mathcal L_d$ the space of all
labellings $c$ such that $c(v)=0$ for every word $v$ of length greater than
$d$, and for $d<0$ we let $\mathcal L_d=0$. Every labelling belongs to
$\mathcal L_d$ for some $d$.

For a labelling $c$ and a vertex $u$ we denote by $c_u$ the labelling such
that $c_u(v)=c(uv)$ for every vertex $v$. So $c_u$ is a labelling of the
whole tree, which is obtained by copying the labels of $c$ on the subtree
rooted at $u$. We have
$(c_u)_{u'}=c_{uu'}$. For a letter $s$ we call $c_s$ a \emph{first subtree}
of $c$, and we denote by $\partial_s$ the linear map $c\mapsto c_s$ from
$\mathcal L$ to $\mathcal L$. It maps $\mathcal L_d$ into
$\mathcal L_{d-1}$. A labelling $c$ is determined by the label $c(\rt)$ of
the root and by its $m+M$ first subtrees. Conversely, for every
$\lambda\in\F_2$ and every choice of a labelling $c^{(s)}$ for every letter
$s$, there is a labelling $c$ such that $c(\rt)=\lambda$ and $c_s=c^{(s)}$
for every letter $s$.

Every letter $s$ will also denote the linear map
\[
     s=I+\partial_s\colon\mathcal L\to\mathcal L,\qquad sc=c+c_s .
\]
A \emph{word} is a finite sequence of letters. A word $g=s_1s_2\cdots s_r$
will also denote the product of the linear maps $s_1,\dots,s_r$, so
$gc=s_1(s_2(\cdots(s_rc)))$; the empty word denotes the identity map $I$.
For a word $g$ we let $\Delta_g=g-I$.

\begin{lemma}\label{lem:letters}
Let $s$ be a letter, let $g$ be a word and let $d\ge0$.
\begin{enumerate}[label=\textup{(\arabic*)}]
\item\label{let1} If $2^r>d$, then $s^{2^r}c=c$ for every
$c\in\mathcal L_d$. The map $s$ is invertible.
\item\label{let2} The map $\Delta_g$ is a sum of products of one or more
of the maps $\partial_{s'}$, where $s'$ is a letter. In particular,
$\Delta_g$ maps $\mathcal L_d$ into $\mathcal L_{d-1}$.
\end{enumerate}
\end{lemma}

\begin{proof}
\ref{let1} The maps $I$ and $\partial_s$ commute, and we work over $\F_2$,
so $s^{2^r}=(I+\partial_s)^{2^r}=I+\partial_s^{\,2^r}$. The map
$\partial_s^{\,2^r}$ maps $\mathcal L_d$ into $\mathcal L_{d-2^r}=0$. So
$s^{2^r}$ is the identity on $\mathcal L_d$. The map $s$ maps
$\mathcal L_d$ into $\mathcal L_d$, and since a power of it is the identity
on $\mathcal L_d$, it maps $\mathcal L_d$ bijectively onto $\mathcal L_d$.
This holds for every $d\ge0$, and $\mathcal L$ is the union of the spaces
$\mathcal L_0\subseteq\mathcal L_1\subseteq\cdots$. Hence $s$ is a
bijection of $\mathcal L$, that is, it is invertible. Note that if
$c\in\mathcal L_d$ and $2^r>d$ then $s^{-1}c=s^{2^r-1}c$.

\ref{let2} If $g=s_1\cdots s_r$, then
$g=(I+\partial_{s_1})\cdots(I+\partial_{s_r})$. Expanding the product, we
get $I$ and a sum of products of one or more of the maps $\partial_{s_l}$.
\end{proof}

\begin{definition}\label{def:invariant}
A subspace $H$ of $\mathcal L$ is \emph{invariant} if $sH=H$ for every
letter $s$, that is, if $H$ is invariant under the group of linear maps of
$\mathcal L$ which is generated by the letters.
\end{definition}

\begin{lemma}\label{lem:invariant}
A subspace $H$ of $\mathcal L$ is invariant if and only if
$\partial_sH\subseteq H$ for every letter $s$, that is, if and only if $H$
contains the first subtrees of its members. If $H$ is invariant, then
$gH=H$ and $\Delta_gH\subseteq H$ for every word $g$.
\end{lemma}

\begin{proof}
If $H$ is invariant then $\partial_sH=(s-I)H\subseteq H$. Conversely,
suppose that $\partial_sH\subseteq H$ for every letter $s$. Then
$sH=(I+\partial_s)H\subseteq H$. Let $c\in H$. Then $c\in\mathcal L_d$ for
some $d$, and by Lemma~\ref{lem:letters}\ref{let1}, $s^{-1}c$ is a power of
$s$ applied to $c$, so it belongs to $H$. Hence $s^{-1}H\subseteq H$, and
$sH=H$. The last statement follows, since $\Delta_g=g-I$.
\end{proof}

So if $H$ is an invariant subspace, then for every word $g$ the map
$c\mapsto gc$ is an invertible linear map of $H$. We call it the
\emph{restriction} of $g$ to $H$.

\begin{lemma}\label{lem:finite0}
Let $H$ be an invariant subspace of $\mathcal L$, let $F$ be a finite set
of words and let $r\ge1$. Suppose that
$\Delta_{g_1}\Delta_{g_2}\cdots\Delta_{g_r}c=0$ for all
$g_1,\dots,g_r\in F$ and all $c\in H$. Then the restrictions to $H$ of the
words in $F$ generate a finite $2$-group of invertible linear maps of $H$.
\end{lemma}

\begin{proof}
Let $g_1,\dots,g_q\in F$. Since $g_l=I+\Delta_{g_l}$, the product
$g_1\cdots g_q$ is the sum, over all subsets $\{l_1<\dots<l_a\}$ of
$\{1,\dots,q\}$, of the products
$\Delta_{g_{l_1}}\cdots\Delta_{g_{l_a}}$. If $a\ge r$, then the product of
the last $r$ factors is zero on $H$, so the whole product is zero on $H$.
Hence on $H$ the map $g_1\cdots g_q$ is a sum of products of fewer than $r$
of the maps $\Delta_g$, $g\in F$. There are finitely many such products, so
there are finitely many such sums. Thus the restrictions to $H$ of all
products of words in $F$ form a finite set of invertible linear maps of
$H$ which is closed under composition. Since the set is finite, every
element of it has finite order, so its inverse is one of its powers. Hence
the set is a group. It is the group
generated by the restrictions to $H$ of the words in $F$.

Let $g$ be a product of words in $F$. As we saw, $g$ is the sum of $I$ and
of products of one or more of the maps $\Delta_{g'}$, $g'\in F$. So
$\Delta_g^{\,r}=(g-I)^r$ is a sum of products of $r$ or more of these maps,
and it is zero on $H$. Let $2^t\ge r$. On $H$ we get
$g^{2^t}=(I+\Delta_g)^{2^t}=I+\Delta_g^{2^t}=I$. Hence the group is a
$2$-group.
\end{proof}

\subsection{Copies}

Let $e$ be the labelling which is $1$ at the root and $0$ at all other
vertices.

\begin{definition}\label{def:copies}
Let $p$ be a labelling.
\begin{enumerate}[label=\textup{(\arabic*)}]
\item For $1\le i\le m$, the \emph{paired copy} $P_i(p)$ is the labelling
whose first subtrees at $x_i$ and at $y_i$ are equal to $p$, and whose
other first subtrees and label of the root are zero \textup{(}that is, the
labelling $c$ such that $c(\rt)=0$, $c_{x_i}=c_{y_i}=p$, and $c_s=0$ for
every letter $s$ other than $x_i$ and $y_i$\textup{)}.
\item For $j\in J$, the \emph{single copy} $S_j(p)$ is the labelling whose
first subtree at $y_j$ is equal to $p$, and whose other first subtrees and
label of the root are zero \textup{(}that is, the labelling $c$ such that
$c(\rt)=0$, $c_{y_j}=p$, and $c_s=0$ for every letter $s$ other than
$y_j$\textup{)}.
\end{enumerate}
\end{definition}

\begin{figure}[ht]
\centering
\begin{tikzpicture}[font=\small]
\foreach \z/\xlab/\ylab/\copytype in {0/{p}/{p}/{$P_i(p)$},6.5/{0}/{p}/{$S_i(p)$}}{
\begin{scope}[xshift=\z cm]
  \node at (0,.6) {\copytype};
  \foreach \x/\letter/\lab/\col in {-1.15/x_i/\xlab/rd,1.15/y_i/\ylab/bl}{
    \draw[thick,\col] (0,0)--node[pos=.62,fill=white,inner sep=1.1pt] {$\letter$} (\x,-.94);
    \filldraw[draw=\col,fill=\col!8] (\x,-.94)--++(-.9,-1.07)--++(1.8,0)--cycle;
    \node at (\x,-1.69) {$\lab$};
  }
  \node[draw,fill=white,circle,inner sep=1.5pt] at (0,0) {$0$};
\end{scope}}
\end{tikzpicture}
\caption{The paired copy and the single copy of $p$ with index $i$, where
$1\le i\le m$. All the other first subtrees are zero.}
\label{fig:copies}
\end{figure}
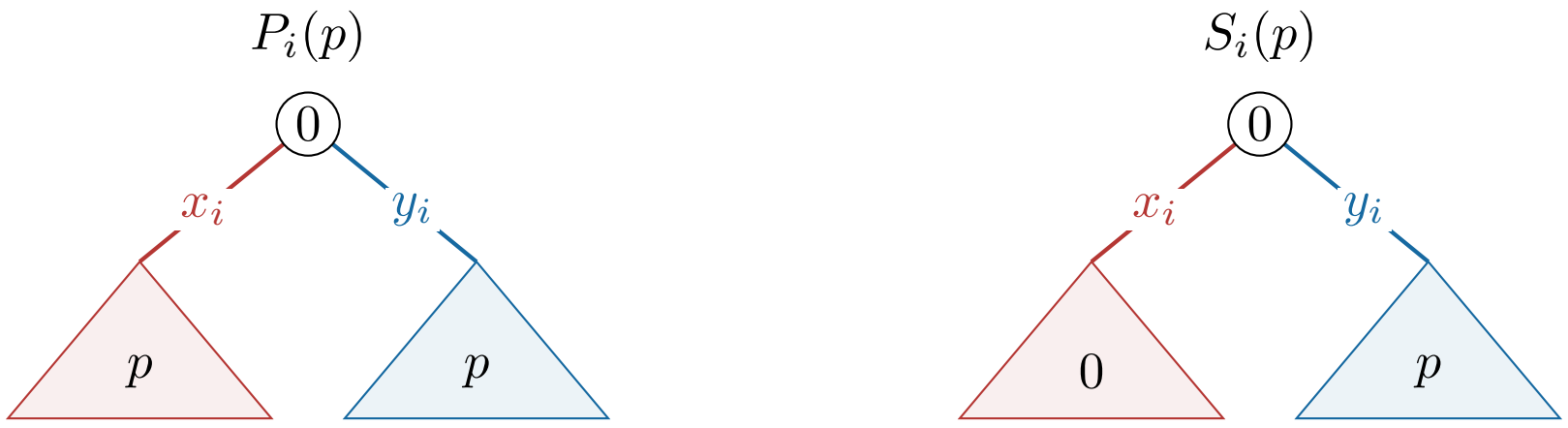

We define linear maps $X_i$, for $1\le i\le m$, and $Y_j$, for $j\in J$,
from $\mathcal L$ to $\mathcal L$:
\[
   X_ic=c_{x_i},\qquad Y_ic=c_{y_i}-c_{x_i}\quad(1\le i\le m),\qquad
   Y_0c=c_{y_0}\quad(\text{if } 0\in J).
\]
So $X_i=\partial_{x_i}$ and $Y_i=\partial_{y_i}-\partial_{x_i}$, and
\begin{equation}\label{eq:letters}
   x_i=I+X_i,\qquad y_i=I+X_i+Y_i\quad(1\le i\le m),\qquad
   y_0=I+Y_0\quad(\text{if } 0\in J).
\end{equation}
By Definition~\ref{def:copies}, the maps $X_i$ and $Y_j$ are zero on $e$,
and for every labelling $p$,
\begin{equation}\label{eq:XY}
   X_iP_{i'}(p)=\begin{cases}p&\text{if } i'=i,\\0&\text{if } i'\ne i,
   \end{cases}\qquad X_iS_{j}(p)=0,\qquad
   Y_jP_{i}(p)=0,\qquad
   Y_jS_{j'}(p)=\begin{cases}p&\text{if } j'=j,\\0&\text{if } j'\ne j.
   \end{cases}
\end{equation}
So $X_i$ recovers $p$ from the paired copy $P_i(p)$, and $Y_j$ recovers
$p$ from the single copy $S_j(p)$.

\subsection{Two small spaces and the weight of a word}

For $1\le i,j\le m$ let $e_i=P_i(e)$ and $e_{ij}=P_i(P_j(e))$. Let $W_1$
be the subspace of $\mathcal L$ spanned by $e$ and $e_1,\dots,e_m$, and let
$W_2$ be the subspace spanned by $W_1$ and all the labellings $e_{ij}$. By
\eqref{eq:XY}, for all $1\le i,i',j\le m$,
\begin{equation}\label{eq:small}
   X_ie_{i'}=\begin{cases}e&\text{if } i'=i,\\0&\text{if } i'\ne i,
   \end{cases}\qquad
   X_ie_{i'j}=\begin{cases}e_j&\text{if } i'=i,\\0&\text{if } i'\ne i,
   \end{cases}
\end{equation}
and every $Y_j$, $j\in J$, is zero on $W_2$.

\begin{lemma}\label{lem:small}
\begin{enumerate}[label=\textup{(\arabic*)}]
\item\label{sm1} $W_1\subseteq W_2\subseteq\mathcal L_2$, and for every
letter $s$ we have $\partial_sW_2\subseteq W_1$,
$\partial_sW_1\subseteq\F_2e$ and $\partial_se=0$. In particular $W_1$ and
$W_2$ are invariant.
\item\label{sm2} On $W_2$, every product of three of the maps
$X_1,\dots,X_m$ is zero, and $X_jX_i$ maps $W_2$ into $\F_2e$. On $W_1$,
every product $X_jX_i$ is zero.
\end{enumerate}
\end{lemma}

\begin{proof}
\ref{sm1} and \ref{sm2} follow from \eqref{eq:small}, since
$\partial_{x_i}=X_i$, $\partial_{y_i}=X_i+Y_i$ and, when $0\in J$,
$\partial_{y_0}=Y_0$,
and the maps $Y_j$ are zero on $W_2$.
\end{proof}

\begin{definition}\label{def:weight}
Let $g=s_1\cdots s_r$ be a word. We say that the letters $x_i$ and $y_i$
have \emph{index} $i$, for $1\le i\le m$. For $1\le i,j\le m$ let
\begin{itemize}
\item $\alpha_i(g)\in\F_2$ be the number, modulo $2$, of the positions
$l\in\{1,\dots,r\}$ such that $s_l$ has index $i$;
\item $\beta_{ji}(g)\in\F_2$ be the number, modulo $2$, of the pairs of
positions $l<l'$ in $\{1,\dots,r\}$ such that $s_l$ has index $j$ and $s_{l'}$ has index $i$.
\end{itemize}
Let $\alpha(g)=(\alpha_1(g),\dots,\alpha_m(g))\in\F_2^m$. The \emph{weight}
of $g$ is
\[
  \omega(g)=\begin{cases}
   1/m&\text{if } \alpha(g)\ne0,\\
   1/m^2&\text{if } \alpha(g)=0 \text{ and } \beta_{ji}(g)\ne0
       \text{ for some } j,i,\\
   1/(mM)&\text{if } \alpha(g)=0 \text{ and } \beta_{ji}(g)=0
       \text{ for all } j,i.
  \end{cases}
\]
\end{definition}

A \emph{monomial} is a product $Z_1Z_2\cdots Z_q$, where $q\ge1$ and every
$Z_l$ is one of the maps $X_i$, $Y_j$.

\begin{lemma}\label{lem:expansion}
Let $g$ be a word.
\begin{enumerate}[label=\textup{(\arabic*)}]
\item\label{ex1} We have
\[
   \Delta_g=\sum_{i=1}^m\alpha_i(g)X_i
        +\sum_{j,i=1}^m\beta_{ji}(g)X_jX_i+\Xi ,
\]
where $\Xi$ is a sum of monomials $Z_1\cdots Z_q$ each of which satisfies
$q\ge3$ or contains some $Y_j$.
\item\label{ex2} On $W_2$ the map $\Delta_g$ is equal to
$\sum_i\alpha_i(g)X_i+\sum_{j,i}\beta_{ji}(g)X_jX_i$, and on $W_1$ it is
equal to $\sum_i\alpha_i(g)X_i$. Explicitly, $\Delta_ge=0$, and for all
$1\le i,j\le m$,
\[
    \Delta_ge_i=\alpha_i(g)\,e,\qquad
    \Delta_ge_{ij}=\alpha_i(g)\,e_j+\beta_{ji}(g)\,e .
\]
\item\label{ex3} The map $g$ fixes every element of $W_1$ if and only if
$\alpha(g)=0$. It fixes every element of $W_2$ if and only if $\alpha(g)=0$
and $\beta_{ji}(g)=0$ for all $j,i$.
\end{enumerate}
\end{lemma}

\begin{proof}
\ref{ex1} Let $g=s_1\cdots s_r$. As in the proof of
Lemma~\ref{lem:letters}, $\Delta_g$ is the sum, over all non-empty subsets
$\{l_1<\dots<l_a\}$ of $\{1,\dots,r\}$, of the products
$\partial_{s_{l_1}}\cdots\partial_{s_{l_a}}$. We substitute
$\partial_{x_i}=X_i$, $\partial_{y_i}=X_i+Y_i$ and, when $0\in J$,
$\partial_{y_0}=Y_0$,
and expand. Then $\Delta_g$ is a sum of monomials. The monomial $X_i$ is
obtained once from every subset $\{l\}$ such that $s_l$ has index $i$. The
monomial $X_jX_i$ is obtained once from every subset $\{l<l'\}$ such that
$s_l$ has index $j$ and $s_{l'}$ has index $i$. All the other monomials
which are obtained have at least three factors or contain some $Y_j$. Since
we work over $\F_2$, this gives \ref{ex1}.

\ref{ex2} The first statement follows from \ref{ex1} and
Lemma~\ref{lem:small}\ref{sm2}, since the maps $Y_j$ are zero on $W_2$. The
formulas follow from it by \eqref{eq:small}.

\ref{ex3} follows from the formulas of \ref{ex2}, because the labellings
$e$ and $e_j$ are linearly independent.
\end{proof}

So $\omega(g)=1/m$ if $g$ is not the identity on $W_1$; and
$\omega(g)=1/m^2$ if $g$ is the identity on $W_1$ and not on $W_2$; and
$\omega(g)=1/(mM)$ if $g$ is the identity on $W_2$. By the formulas of
Lemma~\ref{lem:expansion}\ref{ex2}, the numbers $\alpha_i(g)$ and
$\beta_{ji}(g)$ are determined by the restriction of the map $g$ to $W_2$.
If $g$ and $g'$ are
words, then $\alpha(gg')=\alpha(g)+\alpha(g')$.

\subsection{Admissible labellings and the group}

Let $\mathcal F$ be the set of all finite non-empty sets $F$ of words such
that
\[
      \sum_{g\in F}\omega(g)<1 .
\]

The set $\mathcal F$ is countable. We fix a sequence $F_1,F_2,\dots$ in
which every member of $\mathcal F$ occurs, and we fix an integer $N\ge2$.
We want each of the sets $F_1,F_2,\dots$ to generate a finite subgroup of
the group which we define. By Lemma~\ref{lem:finite0}, for this it is
enough to restrict the letters to an invariant subspace $H$ of
$\mathcal L$ with the following property: for every $k\ge1$ there is a
number $r_k$ such that all the products of $r_k$ maps $\Delta_g$ with
$g\in F_k$ are zero on $H$. We take $r_k=N+k$ for every $k\ge1$.

Here we follow an idea of Golod \cite{GolICM}. In choosing the sets $F$
by their total weight we follow Ershov and Jaikin-Zapirain
\cite[Lemma~5.2 and the following remark]{EJ}, in the form given in
\cite[Proposition~C.5]{EGS}.

\begin{definition}\label{def:admissible}
For an integer $k\ge1$, a \emph{$k$-test} is a sequence
$T=(g_1,\dots,g_{N+k})$ of $N+k$ words $g_1,\dots,g_{N+k}\in F_k$, not
necessarily different. A \emph{test} is a $k$-test for some $k\ge1$. For a
test $T=(g_1,\dots,g_{N+k})$ we denote also by $T$ the linear map
\[
     T=\Delta_{g_1}\Delta_{g_2}\cdots\Delta_{g_{N+k}}\colon
        \mathcal L\to\mathcal L .
\]
A labelling $c$ is \emph{admissible} if $T(c_u)=0$ for every $k\ge1$, every
$k$-test $T$ and every vertex $u\in\mathcal V$. We denote by $U$ the set of
all admissible labellings.
\end{definition}

So a labelling is admissible if every test is zero on it and on all the
labellings $c_u$ which are obtained from it by copying the labels on a
subtree.

\begin{lemma}\label{lem:U}
\begin{enumerate}[label=\textup{(\arabic*)}]
\item\label{U1} $U$ is an invariant subspace of $\mathcal L$.
\item\label{U2} Let $c$ be a labelling all of whose first subtrees are
admissible. Then $c$ is admissible if and only if $Tc=0$ for every test
$T$.
\item\label{U3} $\mathcal L_2\subseteq U$. In particular $e\in U$ and
$W_1\subseteq W_2\subseteq U$.
\end{enumerate}
\end{lemma}

\begin{proof}
\ref{U1} The conditions $T(c_u)=0$ are linear in $c$. If $c\in U$ and $s$
is a letter, then $(c_s)_u=c_{su}$ for every vertex $u$, so $c_s\in U$.

\ref{U2} Every vertex other than the root is of the form $su$ for a letter
$s$ and a vertex $u$, and $c_{su}=(c_s)_u$. So the conditions $T(c_u)=0$
for the vertices $u\ne\rt$ hold because the first subtrees of $c$ are
admissible, and the conditions for $u=\rt$ are $Tc=0$.

\ref{U3} Let $c\in\mathcal L_2$. Then $c_u\in\mathcal L_2$ for every vertex
$u$. A test is a product of $N+k\ge3$ maps $\Delta_g$, so by
Lemma~\ref{lem:letters}\ref{let2} it maps $\mathcal L_2$ into
$\mathcal L_{-1}=0$.
\end{proof}

\begin{definition}\label{def:G}
Let $G$ be the group of invertible linear maps of $U$ which is generated by
the restrictions to $U$ of the $m+M$ letters. For a word $g$, the
restriction of the map $g$ to $U$ is an element of $G$; we say that the
word $g$ \emph{represents} this element, and we denote this element also by
$g$.
\end{definition}

The group $G$ depends on $n$, on the sequence $F_1,F_2,\dots$ and on $N$.
Note that a word acts on the whole space $\mathcal L$, and that different
words can represent the same element of $G$.

\begin{lemma}\label{lem:G}
\begin{enumerate}[label=\textup{(\arabic*)}]
\item\label{G1} Let $F$ be a finite non-empty set of words such that
$\sum_{g\in F}\omega(g)<1$. Then the elements of $G$ which are represented
by the words in $F$ generate a finite $2$-group.
\item\label{G2} Every element of $G$ is represented by a word, and its
order is a power of $2$.
\item\label{G3} $G$ is residually a finite $2$-group.
\end{enumerate}
\end{lemma}

\begin{proof}
\ref{G1} The set $F$ belongs to $\mathcal F$, so $F=F_k$ for some
$k\ge1$. Every sequence of $N+k$ words in $F$ is a $k$-test, so
$\Delta_{g_1}\cdots\Delta_{g_{N+k}}c=0$ for all $g_1,\dots,g_{N+k}\in F$
and all $c\in U$. Now apply Lemma~\ref{lem:finite0} with $H=U$, which is
invariant by Lemma~\ref{lem:U}\ref{U1}, and $r=N+k$.

\ref{G2} For every word $g$ we have $\omega(g)\le1/m<1$, so by \ref{G1}
the order of $g$ in $G$ is a power of $2$. In particular, the inverse of a
letter in $G$ is a power of this letter.

\ref{G3} Let $g\in G$, $g\ne1$. Choose $c\in U$ with $gc\ne c$, and $d$
such that $c\in\mathcal L_d$. The space $U\cap\mathcal L_d$ is finite, and
it is invariant, so every element of $G$ maps it onto itself. The
restriction to $U\cap\mathcal L_d$ is a homomorphism from $G$ onto a finite
group in which the order of every element is a power of $2$, that is, onto
a finite $2$-group, and the image of $g$ is not trivial.
\end{proof}

\begin{lemma}\label{lem:alpha}
\begin{enumerate}[label=\textup{(\arabic*)}]
\item\label{al1} If two words $g,g'$ represent the same element of $G$,
then $\alpha(g)=\alpha(g')$ and $\omega(g)=\omega(g')$. So $\alpha(g)$ and
$\omega(g)$ are defined for every $g\in G$.
\item\label{al2} The map $\alpha\colon G\to\F_2^m$ is a homomorphism, and
$\alpha(x_i)=\alpha(y_i)$ is the $i$-th unit vector for $1\le i\le m$.
\item\label{al3} Let $g\in G$. Then $\alpha(g)=0$ if and only if $g$ fixes
every element of $W_1$. If $g$ fixes every element of $W_1$ then
$\omega(g)\le1/m^2$, and if $g$ fixes every element of $W_2$ then
$\omega(g)=1/(mM)$.
\end{enumerate}
\end{lemma}

\begin{proof}
By Lemma~\ref{lem:U}\ref{U3}, $W_2\subseteq U$. So two words which
represent the same element of $G$ induce the same map on $W_2$, and
\ref{al1} follows from the remark after Lemma~\ref{lem:expansion}. Now
\ref{al2} follows from $\alpha(gg')=\alpha(g)+\alpha(g')$ and
Lemma~\ref{lem:G}\ref{G2}, and \ref{al3} follows from
Lemma~\ref{lem:expansion}\ref{ex3}.
\end{proof}

\begin{lemma}\label{lem:finite}
Let $Q$ be a finite non-empty subset of $G$ such that
$\sum_{g\in Q}\omega(g)<1$. Then $Q$ generates a finite subgroup of $G$. In
particular, the following sets generate finite subgroups of $G$.
\begin{enumerate}[label=\textup{(\arabic*)}]
\item\label{fin1} Every set of at most $m-1$ elements of $G$.
\item\label{fin2} Every set which consists of at most $m-1$ elements of $G$
and of one element which fixes every element of $W_1$.
\item\label{fin3} If $n$ is odd: every set which consists of at most $m-1$
elements of $G$, of at most $m-1$ elements which fix every element of
$W_1$, and of one element which fixes every element of $W_2$.
\end{enumerate}
\end{lemma}

\begin{proof}
For every element of $Q$ choose a word which represents it
(Lemma~\ref{lem:G}\ref{G2}), and let $F$ be the set of these words. By
Lemma~\ref{lem:alpha}\ref{al1}, $\sum_{g\in F}\omega(g)<1$, so by
Lemma~\ref{lem:G}\ref{G1} the elements of $Q$ generate a finite group.

In \ref{fin1} the sum of the weights is at most $(m-1)/m$. In \ref{fin2} it
is at most $(m-1)/m+1/m^2$, by Lemma~\ref{lem:alpha}\ref{al3}. In
\ref{fin3} we have $M=m+1$, and the sum is at most
\[
   \frac{m-1}{m}+\frac{m-1}{m^2}+\frac{1}{m(m+1)}
   <\frac{m-1}{m}+\frac{m-1}{m^2}+\frac1{m^2}=1 . \qedhere
\]
\end{proof}

\section{The lower bound}\label{sec:lower}

In this section we prove that the Tarski number of $G$ is at least $n$
(Corollary~\ref{cor:lower}). By Proposition~\ref{prop:pairs}\ref{pp3}, for
this we have to consider the normalized paradoxical pairs for $G$.

\begin{proposition}\label{prop:even}
Let $(D,D')$ be a normalized paradoxical pair for $G$. Then $|D|\ge m+1$
and $|D'|\ge m+1$.
\end{proposition}

\begin{proof}
By Proposition~\ref{prop:pairs}\ref{pp2}, the subgroup generated by $D$ is
infinite. It is generated by $D\setminus\{1\}$, so $D\setminus\{1\}$ has at
least $m$ elements by Lemma~\ref{lem:finite}\ref{fin1}. The proof for $D'$
is the same.
\end{proof}

If $n$ is even then $n=2m+2$, and Proposition~\ref{prop:even} gives the
lower bound. If $n$ is odd then $n=2m+3$, and we have to prove in addition
the following proposition.

\begin{proposition}\label{prop:odd}
Suppose that $n$ is odd. Then there is no normalized paradoxical pair
$(D,D')$ for $G$ with $|D|=|D'|=m+1$.
\end{proposition}

The proof of Proposition~\ref{prop:odd} is given at the end of this
section.

\emph{The proof is by contradiction. Until the end of the proof of
Proposition~\ref{prop:odd} we assume that $n$ is odd and that
$D=\{1,u_1,\dots,u_m\}$ and $D'=\{1,v_1,\dots,v_m\}$ are sets of $m+1$
elements of $G$ such that $(D,D')$ is a paradoxical pair for $G$.}

\subsection{The actions on the two small spaces}

\begin{lemma}\label{lem:bases}
The $m$ vectors $\alpha(u_i)$, $1\le i\le m$, form a basis of $\F_2^m$,
and so do the $m$ vectors $\alpha(v_j)$, $1\le j\le m$.
\end{lemma}

\begin{proof}
Suppose that $\alpha(u_1),\dots,\alpha(u_m)$ are linearly dependent. After
renumbering, $\alpha(u_m)$ is the sum of the vectors $\alpha(u_i)$ over a
subset $I$ of $\{1,\dots,m-1\}$. Let $g$ be the product of the elements
$u_i$, $i\in I$, in some order. Then $\alpha(u_mg^{-1})=0$, because
$\alpha$ is a homomorphism, so $u_mg^{-1}$ fixes every element of $W_1$ by
Lemma~\ref{lem:alpha}\ref{al3}. The subgroup generated by $D$ is generated
by $u_1,\dots,u_{m-1}$ and $u_mg^{-1}$, so it is finite by
Lemma~\ref{lem:finite}\ref{fin2}. This contradicts
Proposition~\ref{prop:pairs}\ref{pp2}. The proof for $v_1,\dots,v_m$ is the
same.
\end{proof}

\subsection{Two colours}\label{sec:two-colours}

To prove Proposition~\ref{prop:odd} we shall find right cosets $A$ and
$B$ of a finite subgroup of $G$ such that
\[
                       |AD\cup BD'|\le |A|+|B|.
\]
This contradicts Proposition~\ref{prop:pairs}\ref{pp2}.

\begin{definition}\label{def:colours}
Let $p\in U$. For $g\in G$ let $\rho_g(p)=(gp)(\rt)\in\F_2$.
We call $\rho_g(p)$ the \emph{colour} of $g$ with respect to $p$.
The colours $0$ and $1$ are called \emph{white} and \emph{black},
respectively. A non-empty subset $C$ of $G$ has colour $c$ if all
its elements have colour $c$.
\end{definition}

Thus we think of $p$ as inducing a colouring of the elements of $G$
with two colours.

\begin{lemma}\label{lem:colour-step}
Let $p\in W_1$, and write $p=\lambda_0 e+\sum_{i=1}^m\lambda_i e_i$.
Then for all $g,h\in G$,
\begin{equation}\label{eq:colour-step}
  \rho_g(p)=\lambda_0+\sum_{i=1}^m\lambda_i\alpha_i(g),\qquad
 \rho_{gh}(p)-\rho_g(p)=\sum_{i=1}^m\lambda_i\alpha_i(h).
\end{equation}
In particular, the colour of the identity element is $\lambda_0$, and
for every $h\in G$, either $g$ and $gh$ have the same colour for
every $g\in G$, or they have different colours for every $g\in G$.
\end{lemma}

\begin{proof}
The first formula follows from Lemma~\ref{lem:expansion}\ref{ex2}.
The second follows from the first, since $\alpha$ is a homomorphism.
Its right-hand side does not depend on $g$.
\end{proof}

\begin{definition}\label{def:colour-change}
Let $p\in W_1$ and $h\in G$. We say that $h$ \emph{preserves colour}
if $g$ and $gh$ have the same colour for every $g\in G$, and that
$h$ \emph{changes colour} if $g$ and $gh$ have different colours
for every $g\in G$.
\end{definition}

By Lemma~\ref{lem:colour-step}, every element of $G$ either preserves
colour or changes colour.

\begin{lemma}\label{lem:crossing}
Let $p\in W_1\setminus\F_2e$. Then at least one of $u_1,\dots,u_m$
changes colour.
\end{lemma}

\begin{proof}
Write $p$ as in Lemma~\ref{lem:colour-step}. If none of
$u_1,\dots,u_m$ changed colour, then by \eqref{eq:colour-step}
the linear functional
\[
               (z_1,\dots,z_m)\longmapsto\sum_{i=1}^m\lambda_i z_i
\]
would vanish on all the vectors $\alpha(u_1),\dots,\alpha(u_m)$. Since
these vectors form a basis of $\F_2^m$ by Lemma~\ref{lem:bases}, we would
have $\lambda_1=\dots=\lambda_m=0$, a contradiction.
\end{proof}

The two vertices of the following graph will represent two right
cosets of a finite subgroup of $G$, one consisting of white elements
and the other of black elements. Right multiplication by the label
of an arrow will map the coset at its initial vertex onto the coset
at its terminal vertex.

\begin{definition}\label{def:colour-graph}
Let $p\in W_1\setminus\F_2e$. The \emph{graph of $p$} has two
vertices, one white and one black, and $m$ red arrows labelled
$u_1,\dots,u_m$. For every $1\le i\le m$, the arrow labelled $u_i$
starts at the white vertex. If $u_i$ preserves colour, the arrow
is a loop at the white vertex. If $u_i$ changes colour, the arrow
ends at the black vertex, and we call it a \emph{crossing}.

The \emph{label} of a walk $\gamma$ in the graph, denoted by
$\operatorname{lab}(\gamma)\in G$, is the product of the labels
of its successive arrows in the order of traversal, using the
inverse label whenever an arrow is traversed backwards. The empty
walk has label $1$. A walk which traverses only red arrows is a
\emph{red walk}.
\end{definition}

By Lemma~\ref{lem:crossing}, the graph of $p$ has at least one crossing.
Since no red arrow starts at the black vertex, we cannot always
read a word in $u_1,\dots,u_m$ by following the arrows in their
given directions. We shall replace each letter encountered at the
black vertex by a walk starting there.

\begin{samepage}
\begin{definition}\label{def:red-walk}
A \emph{red word} is a word in $u_1,\dots,u_m$ without inverses.
We also write $V$ for the element of $G$ represented by a red word $V$.
Let $p\in W_1\setminus\F_2e$, and let $a$ be the label of a crossing
of the graph of $p$. Let $S$ be the vertex whose colour is $\rho_1(p)$.
For every red word $V=u_{i_1}\cdots u_{i_d}$, the \emph{walk associated
with $V$} is the walk starting at $S$ which is obtained by reading the
letters of $V$ successively, as follows. Suppose that the next letter
to be read is $u_i$.
\begin{enumerate}[label=\textup{(\arabic*)}]
\item If we are at the white vertex, we traverse the arrow labelled $u_i$.
\item If we are at the black vertex and the arrow labelled $u_i$ is a
crossing, we traverse it backwards.
\item If we are at the black vertex and the arrow labelled $u_i$ is a
loop, we traverse the arrow labelled $a$ backwards, then the loop labelled
$u_i$, and then the arrow labelled $a$.
\end{enumerate}
\end{definition}
\end{samepage}

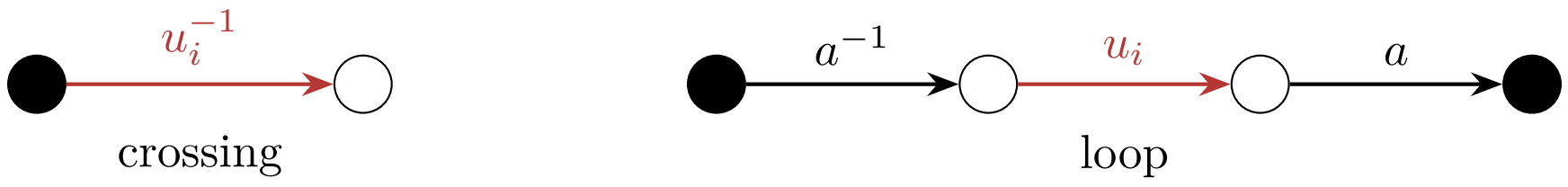
\begin{figure}[ht]
\centering
\begin{tikzpicture}[>=Stealth,font=\small,
 dot/.style={circle,draw,inner sep=0pt,minimum size=12pt}]
\node[dot,fill=black] (b) at (0,0) {};
\node[dot] (w) at (2.4,0) {};
\draw[->,thick,rd] (b)--node[above]{$u_i^{-1}$}(w);
\node at (1.2,-.53) {crossing};
\node[dot,fill=black] (p) at(5,0){};
\node[dot] (q) at(7,0){};
\node[dot] (r) at(9,0){};
\node[dot,fill=black] (s) at(11,0){};
\draw[->,thick] (p)--node[above]{$a^{-1}$}(q);
\draw[->,thick,rd] (q)--node[above]{$u_i$}(r);
\draw[->,thick] (r)--node[above]{$a$}(s);
\node at (8,-.53) {loop};
\end{tikzpicture}
\caption{Reading $u_i$ from black. The two white positions on the
right represent the same vertex, as do the two black positions.}
\label{fig:black-detours}
\end{figure}

Thus, in the second and third cases, the letter $u_i$ is replaced by
$u_i^{-1}$ and $a^{-1}u_i a$, respectively (see
Figure~\ref{fig:black-detours}).

\begin{observation}\label{obs:prefix}
Let $p\in W_1\setminus\F_2e$, let $a$ be the label of a crossing
of the graph of $p$, and let $V=u_{i_1}\cdots u_{i_d}$ be a red word. For $0\le l\le d$, let
$g_l=u_{i_1}\cdots u_{i_l}$, where $g_0=1$, and let $\gamma_l$ be the
walk obtained by reading the first $l$ letters of $V$. Then
\begin{enumerate}[label=\textup{(\arabic*)}]
\item $g_l$ and $\operatorname{lab}(\gamma_l)$ induce the same map on $W_1$.
\item The terminal vertex of $\gamma_l$ has colour $\rho_{g_l}(p)$.
\end{enumerate}
\end{observation}

\begin{proof}
Since $\alpha$ is a homomorphism into $\F_2^m$, we have
\[
             \alpha(u_i^{-1})=\alpha(a^{-1}u_i a)=\alpha(u_i).
\]
Thus $\alpha(\operatorname{lab}(\gamma_l))=\alpha(g_l)$, and (1) follows from
Lemma~\ref{lem:alpha}\ref{al3}. To prove (2), note that when we read
a letter $u_i$, the colour of the current vertex changes if and only
if $u_i$ changes colour. By \eqref{eq:colour-step}, this happens if and
only if the colours of the corresponding consecutive prefixes are
different. Since the initial vertex has colour $\rho_1(p)$, the
assertion follows by induction on $l$.
\end{proof}

In the proof of the next lemma we shall construct a subgroup with
at most $m-1$ generators coming from the red arrows and $m$ further
generators $v_jz_j^{-1}$, where $z_j$ is the label of a red walk.
To apply Lemma~\ref{lem:finite}\ref{fin3}, we shall arrange that
$v_j$ and $z_j$ agree on $W_1$ for every $j$ and on $W_2$ for
one index, say $j=1$.

\begin{lemma}\label{lem:two-target}
Suppose that for some choice of $p\in W_1\setminus\F_2e$ and of the
crossing labelled $a$, there exists a red word such that the label of
its associated walk induces the same map on $W_2$ as $v_1$. Then
there are right cosets $A$ and $B$ of a finite subgroup of $G$ such that
$|AD\cup BD'|\le|A|+|B|$.
\end{lemma}

\begin{proof}
Let $V_1$ be a red word as in the statement of the lemma. For
every $2\le j\le m$, choose a red word $V_j$ such that
$\alpha(V_j)=\alpha(v_j)$. Such a word exists by Lemma~\ref{lem:bases}.
For $1\le j\le m$, let $\gamma_j$ be the walk associated with $V_j$
and put $z_j=\operatorname{lab}(\gamma_j)$. By
Observation~\ref{obs:prefix} and Lemma~\ref{lem:alpha}\ref{al3}, $z_j$
and $v_j$ induce the same map on $W_1$ for every $1\le j\le m$. Moreover,
$z_1$ and $v_1$ induce the same map on $W_2$.

For each $1\le j\le m$, let $T_j$ be the terminal vertex of $\gamma_j$.
Add to the graph a blue arrow labelled $v_j$ from $S$ to $T_j$. Thus,
for each $j$, the walk $\gamma_j$ and the blue arrow labelled $v_j$ have
the same initial and terminal vertices. In particular, $v_jz_j^{-1}$ is
the label of a closed walk based at $S$.

Let $r_0$ and $r_1$ be the labels of the paths from $S$ to the white and
black vertices, respectively, using only the chosen crossing. Thus
\[
        (r_0,r_1)=
        \begin{cases}
          (1,a)&\text{if $S$ is white},\\
          (a^{-1},1)&\text{if $S$ is black}.
        \end{cases}
\]
In either case $r_0a=r_1$.

Let $d_i=0$ if the red arrow labelled $u_i$ ends at the white vertex,
and $d_i=1$ if it ends at the black vertex.
Starting at $S$, we can go to the white vertex, traverse this
arrow and return to $S$ along the reverse of the path labelled $r_{d_i}$.
The label of this closed walk is $r_0u_i r_{d_i}^{-1}$.

The following diagrams show the two kinds of closed walks. In each
diagram we follow the upper path and return along the lower one.
Different positions in a diagram may represent the same vertex.
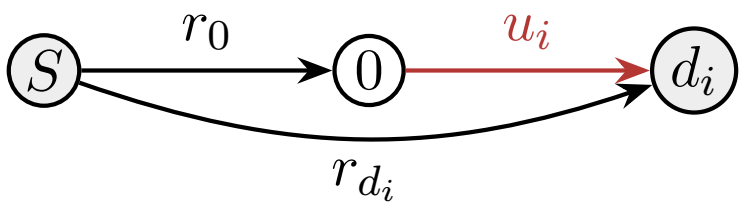
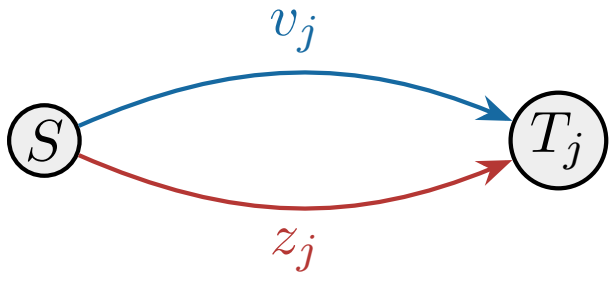
\[
\begin{tikzpicture}[>=Stealth,thick,baseline=-1pt,
   pt/.style={circle,draw,fill=gray!13,minimum size=13pt,inner sep=1pt}]
\node[pt] (s) at (0,0) {$S$};
\node[pt,fill=white] (w) at (2.15,0) {$0$};
\node[pt] (d) at (4.3,0) {$d_i$};
\draw[->] (s)--node[above]{$r_0$}(w);
\draw[->,rd] (w)--node[above]{$u_i$}(d);
\draw[->] (s) to[bend right=19] node[below]{$r_{d_i}$} (d);
\node[pt] (ss) at (7,0) {$S$};
\node[pt] (t) at (10.4,0) {$T_j$};
\draw[->,bl] (ss) to[bend left=23] node[above]{$v_j$}(t);
\draw[->,rd] (ss) to[bend right=23] node[below]{$z_j$}(t);
\end{tikzpicture}
\]
Let $E$ be the subgroup of $G$ generated by the labels of these closed
walks, that is,
\[
 E=\gen{r_0u_i r_{d_i}^{-1},\,v_jz_j^{-1}\mid 1\le i,j\le m}.
\]
For the chosen crossing the first label is $r_0ar_1^{-1}=1$. Hence we
have at most $m-1$ generators of the first kind. Of the second kind,
$v_jz_j^{-1}$ fixes $W_1$ pointwise for $2\le j\le m$, and $v_1z_1^{-1}$
fixes $W_2$ pointwise. Thus $E$ is finite by
Lemma~\ref{lem:finite}\ref{fin3}.

Assign to the white vertex the right coset $Er_0$ and to the black
vertex the right coset $Er_1$. In particular, the coset assigned to
$S$ is $E$.

We claim that every element of $Er_0$ is white and every element of
$Er_1$ is black. Indeed, the label of a red arrow changes colour if and
only if its endpoints have different colours. The same holds for the
blue arrow labelled $v_j$, since $v_j$ agrees on $W_1$ with the label
$z_j$ of a red walk with the same endpoints. Thus, by
\eqref{eq:colour-step}, a walk starting at $S$ with label $g$ ends at
the vertex of colour $\rho_g(p)$. Every element of $E$ is the label of
a closed walk based at $S$, since we can concatenate such walks and
traverse them backwards. Following such a walk by the path labelled
$r_0$ or $r_1$ proves the claim.

Since $r_0u_i r_{d_i}^{-1}\in E$, we have
\[
            Er_0u_i=Er_{d_i},\qquad Er_{d_i}u_i^{-1}=Er_0.
\]
It follows that for every red walk, right multiplication by its label
takes the coset assigned to its initial vertex onto the coset assigned
to its terminal vertex. In particular, $Ez_j$ is the coset assigned to
$T_j$. Since $v_jz_j^{-1}\in E$, we have $Ev_j=Ez_j$.

Take $A=Er_0$ and $B=E$. Each $Au_i$ is one of the two cosets.
Moreover, $A\cdot 1=Er_0$ and $Aa=Er_1$. Since $1,a\in D$, we get
\[
                        AD=Er_0\cup Er_1.
\]
The sets $B,Bv_1,\dots,Bv_m$ are also among these two cosets, so
$BD'\subseteq AD$. Since the two cosets have different colours, they
are disjoint. Hence
\[
                                        |AD\cup BD'|=2|E|=|A|+|B|. \qedhere
\]
\end{proof}

\subsection{Choosing the labelling}

By Lemma~\ref{lem:two-target}, to complete the proof of
Proposition~\ref{prop:odd} it remains to find a labelling
$p\in W_1\setminus\F_2e$, a crossing of the graph of $p$ and a red word
such that the label of the associated walk agrees with $v_1$ on $W_2$.
We first find a red word which itself agrees with $v_1$ on $W_2$. We
then choose $p$ so that passing from the word to the label of its walk
preserves this agreement.

\begin{observation}\label{obs:replacement}
Let $g,h\in G$ induce the same map on $W_1$. If in a product of elements
of $G$ we replace two occurrences of $g$ by $h$, the resulting product
induces the same map on $W_2$ as the original product.
\end{observation}

\begin{proof}
Consider first a single occurrence of $g$, and write the product as
$LgR$, where $L,R\in G$ are the products of the factors to its left
and to its right, respectively. For $w\in W_2$ the change is
\[
                  (LhR)w-(LgR)w=L(h-g)Rw.
\]
By Lemma~\ref{lem:expansion}\ref{ex2}, $Rw-w\in W_1$. Since $g$ and
$h$ agree on $W_1$, we have
\[
           (h-g)Rw=(h-g)w+(h-g)(Rw-w)=(h-g)w.
\]
Also, $\alpha(g)=\alpha(h)$, so the same lemma gives
$(h-g)w\in\F_2e$. Since $Le=e$, we obtain
\[
                         L(h-g)w=(h-g)w.
\]
Thus the change is $(h-g)w$, independently of $L$ and $R$.
In particular, when we replace the second occurrence of $g$ by $h$,
the change is again $(h-g)w$, even though one of the products to its
left or right may have changed. Since the field has characteristic two,
the total change is
\[
                 (h-g)w+(h-g)w=0. \qedhere
\]
\end{proof}

\begin{lemma}\label{lem:red-lift}
There is a red word $V$ which induces the same map on $W_2$ as $v_1$.
\end{lemma}

\begin{proof}
By Lemma~\ref{lem:bases}, there is a red word $V_0$ such that
$\alpha(V_0)=\alpha(v_1)$. By Lemma~\ref{lem:G}\ref{G2}, the element
$v_1V_0^{-1}$ can be represented by a word without inverses. On $W_2$,
$y_i$ agrees with $x_i$ for $1\le i\le m$, and $y_0$ acts trivially
by Lemma~\ref{lem:expansion}\ref{ex2}. Replacing each $y_i$ by $x_i$
for $i\ge1$ and deleting all occurrences of $y_0$, we obtain a word
$Q$ in $x_1,\dots,x_m$ which agrees with $v_1V_0^{-1}$ on $W_2$.

In particular, $\alpha(Q)=\alpha(v_1V_0^{-1})=0$. Since $\alpha(x_i)$
is the $i$-th unit vector, each $x_i$ occurs an even number of times
in $Q$. For each $i$, choose a red word $V_i$ such that
$\alpha(V_i)=\alpha(x_i)$, using Lemma~\ref{lem:bases} again. Thus
$V_i$ and $x_i$ agree on $W_1$.

Replace the occurrences of each $x_i$ in $Q$ by $V_i$, two at a time.
By Observation~\ref{obs:replacement}, the resulting red word $Q'$
still agrees with $v_1V_0^{-1}$ on $W_2$. Hence $V=Q'V_0$ agrees
with $v_1$ on $W_2$.
\end{proof}

\begin{proof}[Proof of Proposition~\ref{prop:odd}]
Fix a red word $V=u_{i_1}\cdots u_{i_d}$ as in Lemma~\ref{lem:red-lift}.
For $0\le l\le d$, put $g_l=u_{i_1}\cdots u_{i_l}$, where $g_0=1$.

For any choice of $p\in W_1\setminus\F_2 e$ and of the crossing labelled
$a$, the occurrences of a given $u_i$ which are read from the black
vertex all give rise to the same replacement, either
$u_i\mapsto u_i^{-1}$ or $u_i\mapsto a^{-1}u_i a$. In either case the
two elements agree on $W_1$. The occurrences read from the white vertex
are unchanged. Thus, by Observation~\ref{obs:replacement}, it suffices
to choose $p$ so that, for each $i$, the number of occurrences of $u_i$
read from the black vertex is even.

By Observation~\ref{obs:prefix}, immediately before we read the $l$-th
letter, the walk is at the black vertex if and only if
$\rho_{g_{l-1}}(p)=1$. Summing these values in $\F_2$ over the positions
at which the letter is $u_i$ gives the parity of the number of
occurrences of $u_i$ read from the black vertex. We therefore require
\[
        \sum_{\substack{1\le l\le d\\ i_l=i}}\rho_{g_{l-1}}(p)=0
                               \qquad (1\le i\le m).
\]
The prefixes $g_{l-1}$ of $V$ are fixed, so each left-hand side is a
sum of linear functionals on $W_1$. Thus we have $m$ homogeneous
linear equations on the $(m+1)$-dimensional space $W_1$.
Choose a nonzero solution $p$.

Since $\alpha(V)=\alpha(v_1)\ne0$ by Lemma~\ref{lem:bases}, some $u_i$
occurs an odd number of times in $V$. As $\rho_g(e)=1$ for every
$g\in G$, the equation for this $i$ fails for $e$. Hence $p\notin\F_2e$.

We can now draw the graph for $p$ and choose any crossing for $a$.
Let $\gamma$ be the walk associated with $V$. For each $i$, we can
make the replacements corresponding to $u_i$ in pairs. By
Observation~\ref{obs:replacement}, $\operatorname{lab}(\gamma)$ agrees
with $V$, and hence with $v_1$, on $W_2$. By
Lemma~\ref{lem:two-target} there are right cosets $A$ and $B$ of a finite
subgroup of $G$ such that $|AD\cup BD'|\le|A|+|B|$. This contradicts
Proposition~\ref{prop:pairs}\ref{pp2}.
\end{proof}

We now return to arbitrary $n\ge6$.

\begin{corollary}\label{cor:lower}
$\T(G)\ge n$.
\end{corollary}

\begin{proof}
If $G$ is amenable then $\T(G)=\infty$. Suppose that $G$ is not amenable.
By Proposition~\ref{prop:pairs}\ref{pp3} there is a normalized paradoxical
pair $(D,D')$ with $|D|+|D'|=\T(G)$. By Proposition~\ref{prop:even},
$|D|\ge m+1$ and $|D'|\ge m+1$. If $n$ is even this gives
$\T(G)\ge2m+2=n$. If $n$ is odd then $|D|$ and $|D'|$ are not both equal to
$m+1$, by Proposition~\ref{prop:odd}, so $\T(G)\ge2m+3=n$.
\end{proof}

\section{Hall's inequality and spaces of colourings}\label{sec:failure}

From now on we consider the following two subsets of $G$
\[
   D_1=\{1,x_1,\dots,x_m\},\qquad D_2=\{1\}\cup\{y_j:j\in J\} .
\]
In Sections~\ref{sec:failure}--\ref{sec:count} we prove that $(D_1,D_2)$ is
a paradoxical pair for $G$ if $N$ is large enough. By
Proposition~\ref{prop:pairs}\ref{pp1}, this is equivalent to proving that
\begin{equation}\label{eq:hall}
    |AD_1\cup BD_2|\ge|A|+|B|
    \qquad\text{for all finite subsets } A,B \text{ of } G .
\end{equation}
We call \eqref{eq:hall} \emph{Hall's inequality} for $D_1,D_2$.

Let $A,B$ be finite subsets of $G$ and put $Z=AD_1\cup BD_2$.
Draw a red arrow $g\to gd$ for each $g\in A$, $d\in D_1$, and a
blue arrow $g\to gd$ for each $g\in B$, $d\in D_2$. The arrows
with $d=1$ are included. Thus $Z$ is the set of the ends of the arrows.
In \eqref{eq:hall} each element of $A\cap B$ is counted twice on
the right, once in each colour, and only once on the left.

\begin{definition}\label{def:rho}
For $p\in U$ and $g\in G$ let $\rho_g(p)=(gp)(\rt)$, as in
Definition~\ref{def:colours}. For a finite subset $C$ of $G$ put
$\rho_C(p)=(\rho_g(p))_{g\in C}\in\F_2^C$.
Thus $\rho_C$ records the colours on $C$ given by $p$.
We say that $p$ \emph{gives colour zero on $C$} if $\rho_C(p)=0$,
that is, if every element of $C$ is white with respect to $p$.
\end{definition}

The maps $\rho_g$ and $\rho_C$ are linear in $p$. In Sections~\ref{sec:copies}
and~\ref{sec:count} we shall construct, whenever $A,B$ are not both empty,
a finite-dimensional invariant subspace $H$ of $U$ such that
\begin{equation}\label{eq:surplus}
                 \dim\rho_Z(H)>\dim\rho_A(H)+\dim\rho_B(H).
\end{equation}
In Lemma~\ref{lem:from-rank} we deduce Hall's inequality from
\eqref{eq:surplus}. The idea is to use $H$ to assign a height to
each element of $A$, as a start of red arrows, to each element of $B$,
as a start of blue arrows, and to each element of $Z$. No arrow goes
up. The heights of the elements of $Z$ sum to $\dim\rho_Z(H)$, while
those of the elements of $A$ and of $B$ sum to
$\dim\rho_A(H)+\dim\rho_B(H)$.

\subsection{Comparing two counts}

We use the next observation in Lemma~\ref{lem:from-rank}
and in Section~\ref{sec:choose-height}.

\begin{observation}\label{obs:cut}
Let $(a_i)_{i\in I}$ and $(b_j)_{j\in J'}$ be families of nonnegative
numbers, the first finite and the second finite or countable.
\begin{enumerate}[label=\textup{(\arabic*)}]
\item\label{cut:sum} If $\sum_i a_i>\sum_j b_j$, then for some positive
value $q$ among the $a_i$ we have
\[
             |\{i:a_i\ge q\}|>|\{j:b_j\ge q\}|.
\]
\item\label{cut:powers} The same conclusion holds if
$\sum_i a_i^r>\sum_j b_j^r$ for some real number $r>0$.
\end{enumerate}
\end{observation}

\begin{proof}
\ref{cut:sum} Draw vertical segments of lengths $a_i$ to the left of
the $y$-axis and of lengths $b_j$ to its right. Each segment starts
on the $x$-axis and extends upwards on a distinct vertical line.
Thus at height $q>0$ the two sides of the displayed inequality count
the segments on the left and on the right that meet the line $y=q$.

Consider the segments of positive length on the left, from longest
to shortest. For each of them choose an unused segment on the right
at least as long, if possible. Since the total length on the left
is greater, at some step this is impossible. Let $q$ be the length
of the first segment for which we fail. Every segment on the right
reaching height $q$ has already been paired with an earlier segment
on the left. The current segment also reaches $q$.

\ref{cut:powers} Apply \ref{cut:sum} to the families $(a_i^r)_{i\in I}$
and $(b_j^r)_{j\in J'}$. For some positive $q$ among the $a_i$ we obtain
\[
        |\{i:a_i^r\ge q^r\}|>|\{j:b_j^r\ge q^r\}|.
\]
Since $x\mapsto x^r$ is strictly increasing on $[0,\infty)$,
this is precisely the required inequality.
\end{proof}

\subsection{From dimensions to Hall's inequality}

Let $C$ be a finite set with a total order, and let $v\in\F_2^C$,
$v\ne0$. The \emph{last coordinate} of $v$ is the largest $g\in C$ such
that the coordinate of $v$ at $g$ is not zero.

\begin{lemma}\label{lem:marks}
Let $C$ be a finite set with a total order and let $X$ be a subspace of
$\F_2^C$. Then the number of elements $g\in C$ such that $g$ is the last
coordinate of some non-zero vector of $X$ is equal to $\dim X$.
Choosing one such vector for each possible last coordinate gives a
basis of $X$.
\end{lemma}

\begin{proof}
Let $C_0$ be the set of these elements, and for every $g\in C_0$ choose
$v_g\in X$ whose last coordinate is $g$. The vectors $v_g$ are linearly
independent, because the last coordinate of a sum of some of them is the
largest of their last coordinates. They span $X$. If $v\in X$ is not zero
and its last coordinate is $g$, then $g\in C_0$ and $v-v_g$ is zero or has
a smaller last coordinate, so we can argue by induction on the last
coordinate.
\end{proof}

Fix an invariant subspace $H$ of $U$. Let $C$ be a finite subset
of $G$. Given a total order on $C$, we mark $g\in C$ if $g$ is the
last coordinate of some non-zero vector of $\rho_C(H)$. We denote
by $\mu_C(g)$ the proportion of the $|C|!$ total orders on $C$ in
which $g$ is marked. We call $\mu_C(g)$ the \emph{height} of $g$
in $C$. The dependence of $\mu_C$ on $H$ is understood.

Averaging over all total orders in this way is Gromov's version
\cite[\S\S3.1 and 3.6]{Gr} of Bartholdi's averaging argument
\cite[Section~2]{Ba}.

\begin{lemma}\label{lem:total-height}
For every finite subset $C$ of $G$,
\begin{equation}\label{eq:mu}
                 \sum_{g\in C}\mu_C(g)=\dim\rho_C(H).
\end{equation}
\end{lemma}

\begin{proof}
By Lemma~\ref{lem:marks}, for every total order on $C$, exactly
$\dim\rho_C(H)$ elements of $C$ are marked. Averaging over all
total orders on $C$, we obtain
\[
\begin{aligned}
\dim\rho_C(H)
  &=\frac1{|C|!}\sum_{\prec}\sum_{g\in C}
           \mathbf 1_{\{g\text{ is marked in }\prec\}}\\
  &=\sum_{g\in C}\frac1{|C|!}\sum_{\prec}
           \mathbf 1_{\{g\text{ is marked in }\prec\}}\\
  &=\sum_{g\in C}\mu_C(g).\qedhere
\end{aligned}
\]
\end{proof}

\begin{lemma}\label{lem:translate-height}
Let $C,Z$ be finite subsets of $G$ and let $d\in G$ be such that
$Cd\subseteq Z$. Then for every $g\in C$,
\begin{equation}\label{eq:along}
              \mu_C(g)=\mu_{Cd}(gd)\ge\mu_Z(gd).
\end{equation}
\end{lemma}

\begin{proof}
The bijection $h\mapsto hd$ from $C$ onto $Cd$ gives a bijection
between the total orders on the two sets. For $h\in C$ and $p\in H$,
\[
           \rho_h(dp)=(h(dp))(\rt)=((hd)p)(\rt)=\rho_{hd}(p).
\]
Since $dH=H$, in corresponding orders $g$ is marked in $C$ if and
only if $gd$ is marked in $Cd$. This proves the equality.

If $gd$ is marked in an order on $Z$, it is also marked in the
induced order on $Cd$. Indeed, if the last non-zero coordinate of
$\rho_Z(p)$ is $gd$, then the last non-zero coordinate of its
restriction $\rho_{Cd}(p)$ is still $gd$.

As the order on $Z$ varies, every order on $Cd$ occurs equally
often. Indeed, once we fix the position of each element of
$Z\setminus Cd$, each order on $Cd$ occurs exactly once in the
remaining positions. Hence $\mu_Z(gd)\le\mu_{Cd}(gd)$.
\end{proof}

\begin{lemma}\label{lem:from-rank}
Suppose that for every pair of finite subsets $A,B$ of $G$ which
are not both empty, there is an invariant subspace $H$ of $U$ such
that, for $Z=AD_1\cup BD_2$,
\[
                \dim\rho_Z(H)>\dim\rho_A(H)+\dim\rho_B(H).
\]
Then $|AD_1\cup BD_2|\ge |A|+|B|$ for all finite subsets $A,B$ of $G$.
\end{lemma}

\begin{proof}
We argue by induction on $|A|+|B|$. If $A=B=\varnothing$ there is
nothing to prove. Otherwise put $Z=AD_1\cup BD_2$ and choose $H$
as in the hypothesis for this pair $A,B$.

To assign heights we draw the arrows in a bipartite graph.
The starts of the arrows form the set
\[
             (A\times\{1\})\cup(B\times\{2\}),
\]
and their ends form a disjoint copy of $Z$. We draw the arrows
\[
\begin{aligned}
  (g,1)&\longrightarrow gd &&(g\in A,\ d\in D_1) &&\text{in red},\\
  (g,2)&\longrightarrow gd &&(g\in B,\ d\in D_2) &&\text{in blue}.
\end{aligned}
\]
We assign height $\mu_A(g)$ to $(g,1)$, height $\mu_B(g)$ to
$(g,2)$ and height $\mu_Z(z)$ to $z\in Z$. In particular, for
each $g\in A\cap B$ the two arrows
\[
                 (g,1)\longrightarrow g\longleftarrow(g,2)
\]
corresponding to $d=1$ have different starts, whose heights may
differ, and a common end.

Since $Ad\subseteq Z$ for $d\in D_1$ and $Bd\subseteq Z$ for
$d\in D_2$, Lemma~\ref{lem:translate-height} gives
\[
\begin{aligned}
      \mu_A(g)&\ge\mu_Z(gd) &&(g\in A,\ d\in D_1),\\
      \mu_B(g)&\ge\mu_Z(gd) &&(g\in B,\ d\in D_2).
\end{aligned}
\]
Thus every arrow starts at least as high as it ends. On the other
hand, by Lemma~\ref{lem:total-height} and the choice of $H$,
\[
\begin{aligned}
  \sum_{z\in Z}\mu_Z(z)
      &=\dim\rho_Z(H)\\
      &>\dim\rho_A(H)+\dim\rho_B(H)\\
      &=\sum_{g\in A}\mu_A(g)+\sum_{g\in B}\mu_B(g).
\end{aligned}
\]

For $C=A,B,Z$ and $q>0$ put $C(q)=\{g\in C:\mu_C(g)\ge q\}$.
Applying Observation~\ref{obs:cut}\ref{cut:sum} to the heights of the
ends on the left and those of the starts of the red and of the blue
arrows together on the right, we obtain $q>0$ such that
\[
                    |Z(q)|>|A(q)|+|B(q)|.
\]
Put $A'=A\setminus A(q)$ and $B'=B\setminus B(q)$. Every arrow
ending in $Z(q)$ starts at height at least $q$. Hence
\[
                  A'D_1\cup B'D_2\subseteq Z\setminus Z(q).
\]
Since $Z(q)$ is non-empty and each of its elements is the end
of an arrow, at least one start has been removed. Thus
$|A'|+|B'|<|A|+|B|$, and by induction
\[
\begin{aligned}
 |Z|&\ge |Z(q)|+|A'D_1\cup B'D_2|\\
    &\ge |Z(q)|+|A'|+|B'|\\
    &> |A(q)|+|B(q)|+|A'|+|B'|=|A|+|B|. \qedhere
\end{aligned}
\]
\end{proof}

\subsection{The numerical hypothesis for the upper bound}\label{sec:scale}

By Lemma~\ref{lem:from-rank}, to prove Hall's inequality it suffices to
find, for every pair of finite subsets $A,B$ of $G$ which are not both
empty, an invariant subspace $H$ of $U$ which satisfies
\eqref{eq:surplus}, where $Z=AD_1\cup BD_2$. We shall give a sufficient
condition for the existence of such subspaces in terms of the weights of
the tests.

Recall that a $k$-test $T=(g_1,\ldots,g_{N+k})$ is a sequence of
$N+k$ words in $F_k$, with repetitions allowed. We define its weight by
\[
                \omega(T)=\prod_{i=1}^{N+k}\omega(g_i).
\]
For each $k$ there are $|F_k|^{N+k}$ such tests. Nevertheless, by
choosing $N$ sufficiently large we can make the sum of the weights
of all tests arbitrarily small. We shall need the same assertion
for the sum of the $r$-powers of their weights for some $r\in(0,1)$.
The reason for taking $r<1$ is that in Section~\ref{sec:choose-height}
we shall need \eqref{eq:total} below. For $r=1$ its right-hand side
is $1$, whereas its left-hand side is greater than $1$.

\begin{lemma}\label{lem:theta}
There exist $r\in(0,1)$ and an integer $N_0$ such that for all
$N\ge N_0$ we have
\begin{equation}\label{eq:total}
                   1+\sum_T\omega(T)^r<m^{1-r},
\end{equation}
where the sum is over all tests.
\end{lemma}

\begin{proof}
By Definition~\ref{def:weight}, the weight of each word belongs to
\[
           \left\{\frac1m,\frac1{m^2},\frac1{mM}\right\}.
\]
Since $M\ge m$, for every $F\in\mathcal F$ we have
\[
             \frac{|F|}{mM}\le\sum_{g\in F}\omega(g)<1.
\]
Thus $|F|<mM$.

For each $F\in\mathcal F$ define the function $s_F\colon[0,1]\to\mathbb R$ by
\[
                     s_F(r)=\sum_{g\in F}\omega(g)^r .
\]
Although $\mathcal F$ is infinite, only finitely many distinct functions
$s_F$ occur. Indeed, each sum has fewer than $mM$ terms and each term
is one of $m^{-r}$, $m^{-2r}$ and $(mM)^{-r}$.

Each of these functions is continuous and satisfies $s_F(1)<1$.
Since there are only finitely many of them, we can choose a single
$r\in(0,1)$ sufficiently close to $1$ that
\[
                 \delta=\max_{F\in\mathcal F}s_F(r)<1.
\]

For a fixed $k$ we have
\[
\begin{aligned}
\sum_{T\text{ a }k\text{-test}}\omega(T)^r
  &=\sum_{g_1,\ldots,g_{N+k}\in F_k}
      \omega(g_1)^r\cdots\omega(g_{N+k})^r\\
  &=\left(\sum_{g\in F_k}\omega(g)^r\right)^{N+k}\\
  &=s_{F_k}(r)^{N+k}.
\end{aligned}
\]
The second equality follows from the distributive law.
Summing over $k$, we get
\[
\begin{aligned}
 \sum_T\omega(T)^r
   &=\sum_{k\ge1}s_{F_k}(r)^{N+k}\\
   &\le\sum_{k\ge1}\delta^{N+k}\\
   &=\frac{\delta^{N+1}}{1-\delta},
\end{aligned}
\]
where the sum on the left is over all tests.
Since $0<\delta<1$, this tends to zero as $N$ tends to infinity.
Since $m\ge2$ and $r<1$, we have $m^{1-r}-1>0$. We can therefore
choose $N_0$ so that for every $N\ge N_0$ we have
\[
          \frac{\delta^{N+1}}{1-\delta}<m^{1-r}-1,
\]
as required.
\end{proof}

\begin{proposition}\label{prop:hall}
Suppose that \eqref{eq:total} holds for some $r\in(0,1)$. Then
\[
                |AD_1\cup BD_2|\ge |A|+|B|
\]
for all finite subsets $A,B$ of $G$.
\end{proposition}

We prove Proposition~\ref{prop:hall} in Sections~\ref{sec:copies}
and~\ref{sec:count}.

\section{Colourings on \texorpdfstring{$Z$}{Z}}\label{sec:copies}

Recall that
\[
    D_1=\{1,x_1,\ldots,x_m\},\qquad D_2=\{1\}\cup\{y_j:j\in J\}.
\]
Fix finite sets $A,B\subseteq G$, not both empty, and let
$Z=AD_1\cup BD_2$. We seek an invariant subspace $H$ of $U$ which
satisfies \eqref{eq:surplus}.

\subsection{Reading the two ends of an arrow}

Recall from Definition~\ref{def:rho} that each labelling $c\in U$
gives a colouring of $G$. The colour of an element $g\in G$ is
\[
                      \rho_g(c)=(gc)(\rt)\in\F_2.
\]
The change of colour along an arrow $g\to gs$ is the colour of its
end minus the colour of its start.

Let $c\in U$ and let $s$ be a letter. Recall that $c_s$ is the
labelling of the whole tree given by $c_s(v)=c(sv)$ for every
vertex $v$ of the tree. Since $sc=c+c_s$, we have
\[
\begin{aligned}
 \rho_{gs}(c)
   &=(g(sc))(\rt)\\
   &=(g(c+c_s))(\rt)\\
   &=\rho_g(c)+\rho_g(c_s).
\end{aligned}
\]
Thus
\begin{equation}\label{eq:read}
           \rho_{gs}(c)-\rho_g(c)=\rho_g(c_s).
\end{equation}
In other words, the change of colour along the arrow $g\to gs$ is
the colour of $g$ in the colouring given by the first subtree $c_s$.
For $c\in W_1$ this change is independent of $g$, as we saw
in \eqref{eq:colour-step}.

Recall that for every labelling $c$ and every $1\le i\le m$,
\[
             X_i c=c_{x_i},\qquad Y_i c=c_{y_i}-c_{x_i},
\]
and $Y_0c=c_{y_0}$ if $0\in J$. In particular,
\[
             c_{x_i}=X_i c,\qquad c_{y_i}=X_i c+Y_i c.
\]
Thus, by Definition~\ref{def:copies},
\[
  c=\lambda e+\sum_{i=1}^m P_i(X_i c)+\sum_{j\in J} S_j(Y_j c),
 \qquad \lambda=c(\rt).
\]
So every labelling is the sum of a multiple of $e$, of paired copies and
of single copies. In Section~\ref{sec:choose-labellings} we build
labellings in this form.

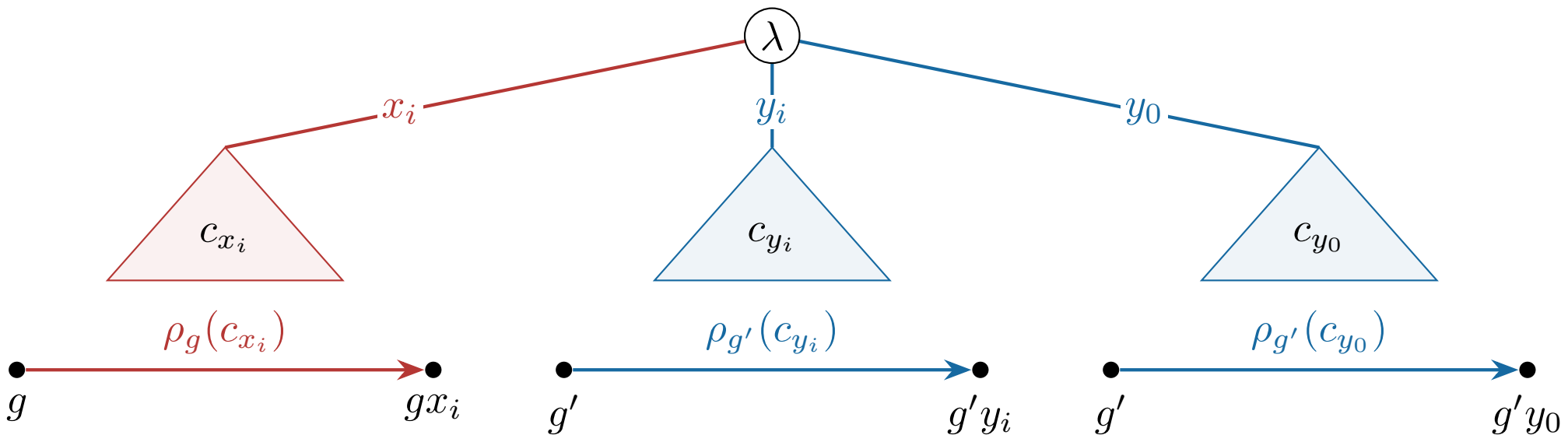
\begin{figure}[!ht]
\centering
\begin{tikzpicture}[>=Stealth,font=\small,
  pt/.style={circle,fill,inner sep=1.4pt}]
  \foreach \x/\letter/\lab/\col in {-4.65/x_i/{c_{x_i}}/rd,0/y_i/{c_{y_i}}/bl,4.65/y_0/{c_{y_0}}/bl}{
    \draw[thick,\col] (0,0)--node[pos=.68,fill=white,inner sep=1pt] {$\letter$} (\x,-.95);
    \filldraw[draw=\col,fill=\col!7] (\x,-.95)--++(-1,-1.13)--++(2,0)--cycle;
    \node at (\x,-1.72) {$\lab$};
  }
  \node[draw,fill=white,circle,inner sep=1.5pt] at (0,0) {$\lambda$};
  \foreach \x/\from/\to/\change/\col in {-4.65/g/{gx_i}/{\rho_g(c_{x_i})}/rd,0/{g'}/{g'y_i}/{\rho_{g'}(c_{y_i})}/bl,4.65/{g'}/{g'y_0}/{\rho_{g'}(c_{y_0})}/bl}{
    \begin{scope}[xshift=\x cm]
      \node[pt,label=below:{$\from$}] (p) at (-1.77,-2.84) {};
      \node[pt,label=below:{$\to$}] (q) at (1.77,-2.84) {};
      \draw[->,thick,\col] (p)--node[above]{$\change$}(q);
    \end{scope}
  }
\end{tikzpicture}
\caption{The first subtrees of $c$ at the indicated letters and the
changes of colour along the corresponding arrows, where $g\in A$
and $g'\in B$. The branch and arrow labelled $y_0$ occur only for
odd $n$.}
\label{fig:read}
\end{figure}

Suppose that $c\in U$ gives colour zero on $Z$. Since $1\in D_1\cap D_2$,
we have $A\cup B\subseteq Z$. Thus both ends of each red arrow
$g\to gx_i$ with $g\in A$ and each blue arrow $g'\to g'y_j$ with
$g'\in B$, $j\in J$, belong to $Z$ (see Figure~\ref{fig:read}).
Hence the change of colour along each of these arrows is zero.

Applying \eqref{eq:read} to the red arrows, we obtain
\[
                 \rho_g(X_i c)=0\qquad(g\in A,\ 1\le i\le m).
\]
Similarly, applying \eqref{eq:read} to the blue arrows, we obtain
\[
       \rho_g(X_i c)+\rho_g(Y_i c)=0\qquad(g\in B,\ 1\le i\le m),
\]
and, if $0\in J$,
\[
                         \rho_g(Y_0c)=0\qquad(g\in B).
\]
Consequently, since we work over $\F_2$,
\begin{equation}\label{eq:blue}
\begin{gathered}
       \rho_A(X_i c)=0,\qquad \rho_B(X_i c)=\rho_B(Y_i c)
                     \quad(1\le i\le m),\\
       \rho_B(Y_0 c)=0\quad\text{if }0\in J.
\end{gathered}
\end{equation}

\subsection{Choosing labellings}\label{sec:choose-labellings}

We shall choose labellings in $U$ whose colourings on $Z$ are
linearly independent. The subspace $H$ of \eqref{eq:surplus} will be
contained in their span. We make the choice by induction on $k\ge1$.
If we choose a labelling $p$ at step $k$, we call
\[
                          h(p)=\frac1k
\]
its \emph{height}. Thus the height of $p$ records the step at which
we choose it. We shall no longer use the heights of Section~\ref{sec:failure}.

At step $k$ we shall define a subspace $C_{1/k}$ of $\mathcal L$
and choose labellings in $C_{1/k}\cap U$ so that the colourings
on $Z$ of all the labellings chosen up to and including step $k$
form a basis of
\[
                       \rho_Z(C_{1/k}\cap U).
\]

\emph{Step $1$.} Put $C_1=\F_2e$ and choose $e$. This is possible
since $e\in U$ by Lemma~\ref{lem:U}\ref{U3} and $\rho_Z(e)\ne0$,
being the constant colouring $1$ on the nonempty set $Z$.

\emph{Step $k$, where $k\ge2$.} Let $C_{1/k}$ be the subspace of
$\mathcal L$ spanned by $e$ and the following copies of labellings
chosen at earlier steps. For each labelling $p$ chosen at step
$\ell<k$, include
\begin{itemize}
\item the paired copies $P_i(p)$, $1\le i\le m$, if $m\ell\le k$,
\item the single copies $S_j(p)$, $j\in J$, if $mM\ell\le k$.
\end{itemize}

These two conditions ensure that $X_i C_{1/k}$ lies in the span
of the labellings chosen at steps $\ell\le k/m$, and $Y_j C_{1/k}$
in the span of those chosen at steps $\ell\le k/(mM)$. More generally, by Lemma~\ref{lem:tests} below,
$\Delta_g C_{1/k}$ lies in the span of the labellings chosen at
steps $\ell\le\omega(g)k$.

Every copy used in defining $C_{1/(k-1)}$ is also used in defining
$C_{1/k}$. Hence
\[
 C_{1/(k-1)}\cap U\subseteq C_{1/k}\cap U,\qquad
 \rho_Z(C_{1/(k-1)}\cap U)\subseteq \rho_Z(C_{1/k}\cap U).
\]
By induction, the colourings on $Z$ of the previously chosen
labellings form a basis of the smaller space of colourings.
Extend it to a basis of the larger space. For each new basis
vector $v$, choose one labelling $p\in C_{1/k}\cap U$ such that
$\rho_Z(p)=v$. These are the labellings chosen at step $k$. If the
two spaces of colourings coincide, we choose no labellings at this
step.

This completes the construction. Altogether we choose at most
$|Z|$ labellings, since their colourings on $Z$ are linearly
independent in $\F_2^Z$.

\begin{definition}\label{def:Vq}
For every real number $q>0$ let
\[
\begin{gathered}
    V_q=\operatorname{span}\{p:p\text{ was chosen and }h(p)\ge q\},\\
    f(q)=\dim V_q,\qquad f_B(q)=\dim\rho_B(V_q).
\end{gathered}
\]
We extend the definition of $C_q$ to all real numbers $q>0$: for every
integer $k\ge1$ we let
\[
 C_q=C_{1/k}\quad\text{if }\frac1{k+1}<q\le\frac1k,
 \qquad\text{and}\qquad C_q=0\quad\text{if }q>1.
\]
\end{definition}

Thus $V_q=V_{1/k}$ for $1/(k+1)<q\le1/k$, and $V_q=0$ for $q>1$.
If $t\ge q$, then $V_t\subseteq V_q$ and $C_t\subseteq C_q$.

\begin{lemma}\label{lem:pick}
For every $q>0$ we have $V_q\subseteq C_q\cap U$,
\[
 \rho_Z(V_q)=\rho_Z(C_q\cap U),\qquad
             \rho_Z|_{V_q}\text{ is injective}.
\]
For $0<q\le1$ we have
\begin{equation}\label{eq:allcopies}
 C_q=\F_2 e\ \oplus\ \bigoplus_{i=1}^m P_i(V_{mq})
                    \oplus\ \bigoplus_{j\in J} S_j(V_{mMq}).
\end{equation}
Consequently, for every $q>0$,
\[
        X_i C_q\subseteq V_{mq}\quad(1\le i\le m),\qquad
        Y_j C_q\subseteq V_{mMq}\quad(j\in J).
\]
In particular, all first subtrees of members of $C_q$ belong to
$V_{mq}$.
\end{lemma}

\begin{proof}
For $q>1$ both spaces are zero. Suppose that
$1/(k+1)<q\le1/k$. Then $V_q$ is spanned by the labellings
chosen in the first $k$ steps. They belong to $C_{1/k}\cap U$
and their colourings on $Z$ form a basis of $\rho_Z(C_{1/k}\cap U)$.
In particular, a linear combination of these labellings gives
colour zero on $Z$ if and only if all its coefficients are zero. This
proves the first assertions since $C_q=C_{1/k}$.

Let $p$ be a labelling chosen at step $\ell$. Since
$k\le1/q<k+1$ and $m\ell$ is an integer,
\[
       m\ell\le k
       \quad\Longleftrightarrow\quad m\ell\le 1/q
       \quad\Longleftrightarrow\quad h(p)\ge mq.
\]
Similarly, $mM\ell\le k$ if and only if $h(p)\ge mMq$.
Either condition implies $\ell<k$, since $m\ge2$.
Thus the paired copies used to define $C_q$ span the sum of the
spaces $P_i(V_{mq})$, and the single copies span the sum of the
spaces $S_j(V_{mMq})$.

The sum in \eqref{eq:allcopies} is direct by \eqref{eq:XY}.
Indeed, applying $X_i$ recovers the labelling in the $i$-th
paired copy and annihilates all other summands. Similarly, $Y_j$
recovers the labelling in the $j$-th single copy and annihilates
all other summands. This also proves the inclusions for $X_i$ and
$Y_j$.

Finally, if $c\in C_q$, then
\[
          c_{x_i}=X_i c,\qquad c_{y_i}=X_i c+Y_i c,
\]
and $c_{y_0}=Y_0c$ if $0\in J$. Since $V_{mMq}\subseteq V_{mq}$,
all these labellings belong to $V_{mq}$.
\end{proof}

\section{Labellings giving colour zero on \texorpdfstring{$Z$}{Z}}\label{sec:count}

Assume that \eqref{eq:total} holds for some $r\in(0,1)$.
Keep the notation of Section~\ref{sec:copies}. In particular,
$A,B$ are finite subsets of $G$, not both empty, and
$Z=AD_1\cup BD_2$. By Lemma~\ref{lem:from-rank}, it suffices to
construct an invariant subspace $H$ of $U$ which satisfies
\eqref{eq:surplus}.

In Section~\ref{sec:choose-H} we define, for every $0<q\le1$, the space
$K$ of the admissible labellings in $C_q$ which give colour zero on $Z$,
and an invariant subspace $H$ of $V_{mq}$. Estimating $\dim K$ in two
ways, we bound $\dim\ker(\rho_A|_H)$ from below. One of the two estimates
counts the conditions which the tests impose on $C_q$; we bound their
number in Section~\ref{sec:tests}. In Section~\ref{sec:choose-height} we
choose $q$.

\subsection{The tests}\label{sec:tests}

Let $q>0$. By Lemma~\ref{lem:pick}, all the first subtrees of a
labelling $c\in C_q$ belong to $V_{mq}\subseteq U$. Hence, by
Lemma~\ref{lem:U}\ref{U2}, to determine whether $c$ is admissible
it suffices to apply the tests to $c$ itself.

For a single test $T$, the condition $Tc=0$ imposes
$\dim T C_q$ independent linear equations on $C_q$. We first
bound this dimension. Recall that $f(t)=\dim V_t$ for every $t>0$.

\begin{lemma}\label{lem:tests}
For every $q>0$, every word $g$ and every test $T$ we have
\[
    \Delta_g C_q\subseteq V_{q/\omega(g)},\qquad
    TC_q\subseteq V_{q/\omega(T)}.
\]
In particular, $\dim T C_q\le f(q/\omega(T))$.
\end{lemma}

\begin{proof}
By Lemma~\ref{lem:pick}, $X_i C_q\subseteq V_{mq}$ and
$Y_j C_q\subseteq V_{mMq}$. Since $V_t\subseteq C_t$ for every $t>0$,
we have
\[
       X_jX_i C_q\subseteq X_j V_{mq}
                 \subseteq X_j C_{mq}\subseteq V_{m^2q}.
\]
More generally, repeating these inclusions shows that a monomial
with $a$ factors of the form $X_i$ and $b$ factors of the form $Y_j$
maps $C_q$ into $V_{m^a(mM)^b q}$.
In particular, every monomial containing a $Y_j$ maps $C_q$ into
$V_{mMq}$. Every monomial with at least three factors maps $C_q$
into $V_{m^3q}\subseteq V_{mMq}$, since $m^2\ge M$.

Recall from Lemma~\ref{lem:expansion}\ref{ex1} that
\[
 \Delta_g=\sum_{i=1}^m\alpha_i(g)X_i+
           \sum_{j,i=1}^m\beta_{ji}(g)X_jX_i+\Xi,
\]
where each monomial in $\Xi$ contains a $Y_j$ or has at least three
factors. The three terms on the right map $C_q$ into
$V_{mq}$, $V_{m^2q}$ and $V_{mMq}$, respectively. Since $M\ge m$,
\[
                    V_{mMq}\subseteq V_{m^2q}\subseteq V_{mq}.
\]
If $\alpha(g)=0$ the first sum vanishes, and if
in addition all $\beta_{ji}(g)$ are zero the second sum vanishes
as well. This gives the first inclusion by Definition~\ref{def:weight}.

Now let $T=(g_1,\ldots,g_{N+k})$ be a $k$-test. Applying the first
inclusion successively, starting with $\Delta_{g_{N+k}}$ and using
$V_t\subseteq C_t$ at each step, we obtain
\[
 TC_q=\Delta_{g_1}\cdots\Delta_{g_{N+k}}C_q
 \subseteq V_{q/(\omega(g_1)\cdots\omega(g_{N+k}))}
 =V_{q/\omega(T)}.
\]
\end{proof}

\subsection{Choosing the invariant subspace}\label{sec:choose-H}

For each $0<q\le1$ we shall construct an invariant subspace $H$
of $U$ contained in $V_{mq}$. In Section~\ref{sec:choose-height} we
shall show that it satisfies \eqref{eq:surplus} for at least one value
of $q$.

Fix $0<q\le1$. By Lemma~\ref{lem:pick}, $\rho_Z$ is injective on
$V_{mq}$. Thus $\dim\rho_Z(H)=\dim H$ for every subspace $H$ of $V_{mq}$,
and by the rank-nullity formula \eqref{eq:surplus} is equivalent to
\[
                     \dim\ker(\rho_A|_H)>\dim\rho_B(H).
\]

Let $c$ be an admissible labelling in $C_q$ which gives colour zero on
$Z$. By \eqref{eq:blue}, each first subtree $X_ic$ gives colour zero on
$A$ and gives the same colouring on $B$ as $Y_ic$. The point is that
$X_ic$ belongs to $V_{mq}$, whereas $Y_ic$ belongs to the smaller space
$V_{mMq}\subseteq V_{m^2q}$ (Lemma~\ref{lem:pick}). So $X_ic$ is a
labelling in $V_{mq}$ whose colouring on $B$ is already given by
$V_{m^2q}$. This leads to the following definition.

\begin{definition}\label{def:KH}
Let $0<q\le1$. Let
\[
   K=\{c\in C_q\cap U:\rho_Z(c)=0\},\qquad
   H=\{p\in V_{mq}:\rho_B(p)\in\rho_B(V_{m^2q})\}.
\]
So $K$ is the space of all admissible labellings in $C_q$ which give
colour zero on $Z$.
\end{definition}

\begin{lemma}\label{lem:choice-H}
Let $0<q\le1$, and let $K$ and $H$ be as in Definition~\ref{def:KH}.
\begin{enumerate}[label=\textup{(\arabic*)}]
\item\label{choice-inv} $V_{m^2q}\subseteq H\subseteq V_{mq}$ and
$H$ is invariant.
\item\label{choice-B} $\rho_B(H)=\rho_B(V_{m^2q})$.
\item\label{choice-A} For every $c\in K$ and every $1\le i\le m$,
we have $X_i c\in H$ and $\rho_A(X_i c)=0$. In particular,
$X_i c\in\ker(\rho_A|_H)$.
\end{enumerate}
\end{lemma}

\begin{proof}
\ref{choice-inv} The inclusions follow from the definition of $H$
since $V_{m^2q}\subseteq V_{mq}$. By Lemma~\ref{lem:pick}, all the
first subtrees of a labelling in $V_{mq}$ belong to $V_{m^2q}$.
Hence $H$ contains all the first subtrees of its members and is
invariant by Lemma~\ref{lem:invariant}.

\ref{choice-B} By definition, $\rho_B(H)\subseteq\rho_B(V_{m^2q})$.
The reverse inclusion follows from $V_{m^2q}\subseteq H$.

\ref{choice-A} Let $c\in K$ and $1\le i\le m$. By
Lemma~\ref{lem:pick}, $X_i c\in V_{mq}$ and $Y_i c\in V_{mMq}$.
Since $M\ge m$, it follows from \eqref{eq:blue} that
\[
        \rho_B(X_i c)=\rho_B(Y_i c)\in\rho_B(V_{mMq})
                                \subseteq\rho_B(V_{m^2q}).
\]
Thus $X_i c\in H$. Also, $\rho_A(X_i c)=0$ by \eqref{eq:blue}.
\end{proof}

By Lemma~\ref{lem:choice-H}\ref{choice-B} and the definition of $f_B$,
we have $\dim\rho_B(H)=f_B(m^2q)$. It therefore suffices to find
$0<q\le1$ for which
\begin{equation}\label{eq:red-difference}
                     \dim\ker(\rho_A|_H)>f_B(m^2q).
\end{equation}
We shall obtain a lower bound on the left hand side by estimating
$\dim K$ in two ways.

\begin{lemma}\label{lem:zero}
Let $0<q\le1$, and let $H$ be as in Definition~\ref{def:KH}. Then
\begin{equation}\label{eq:zero}
 m\dim\ker(\rho_A|_H)\ \ge\
      1+m f(mq)+M f_B(mMq)-f(q)-\sum_T f(q/\omega(T)).
\end{equation}
\end{lemma}

\begin{proof}
\emph{We first bound $\dim K$ from below} by counting the conditions
defining $K$ in $C_q$. By \eqref{eq:allcopies},
\[
                      \dim C_q=1+m f(mq)+M f(mMq).
\]
To obtain $K$ we first impose the tests on $C_q$ and then require
the colouring on $Z$ to be zero. Each test $T$ imposes at most
$f(q/\omega(T))$ independent conditions by Lemma~\ref{lem:tests}.
Since $f(t)=0$ for $t>1$, only tests of weight at least $q$
can contribute, and there are finitely many of these by \eqref{eq:total}. By Lemma~\ref{lem:pick},
\[
       \dim\rho_Z(C_q\cap U)=\dim\rho_Z(V_q)=\dim V_q=f(q).
\]
Thus requiring colour zero on $Z$ imposes $f(q)$ further
independent linear equations. Hence
\[
 \dim K\ge 1+m f(mq)+M f(mMq)-\sum_T f(q/\omega(T))-f(q).
\]

\emph{We now bound $\dim K$ from above.}
By Lemma~\ref{lem:choice-H}\ref{choice-A}, we have a linear map
\[
 \Phi\colon K\longrightarrow \big(\ker(\rho_A|_H)\big)^m,\qquad
       \Phi(c)=(X_1c,\ldots,X_mc).
\]
Its rank is at most $m\dim\ker(\rho_A|_H)$. If $c\in\ker\Phi$,
then $X_i c=0$ for every $1\le i\le m$. Hence \eqref{eq:blue} gives
\[
                 \rho_B(Y_j c)=0\qquad(j\in J),
\]
including $j=0$ when present. On $\ker\Phi$ the map
$c\mapsto(Y_j c)_{j\in J}$ is injective. Indeed, if all the $Y_j c$
also vanish, then all the first subtrees of $c$ are zero, so
$c=c(\rt)e$. Since $\rho_Z(c)=0$ and $e$ gives the constant
colouring $1$ on the nonempty set $Z$, we have $c=0$.

For $c\in\ker\Phi$ each $Y_j c$ belongs to
$\ker(\rho_B|_{V_{mMq}})$. Since $|J|=M$, the injectivity just
proved gives
\[
     \dim\ker\Phi\le M\dim\ker(\rho_B|_{V_{mMq}})
                   =M\big(f(mMq)-f_B(mMq)\big).
\]
Applying the rank-nullity formula to $\Phi$, we obtain
\[
          \dim K\le m\dim\ker(\rho_A|_H)+M\big(f(mMq)-f_B(mMq)\big).
\]

Comparing the two bounds on $\dim K$ and cancelling $M f(mMq)$
gives \eqref{eq:zero}.
\end{proof}

\subsection{Choosing the height}\label{sec:choose-height}

By Section~\ref{sec:choose-H}, it remains to find $0<q\le1$ for which
\eqref{eq:red-difference} holds. By Lemma~\ref{lem:zero}, it suffices to
find $q$ such that
\begin{equation}\label{eq:first-stage}
        m f(mq)+M f_B(mMq)
              > f(q)+\sum_T f(q/\omega(T))+m f_B(m^2q).
\end{equation}
Indeed, if \eqref{eq:first-stage} holds, then \eqref{eq:zero} gives
\[
                    m\dim\ker(\rho_A|_H)>1+m f_B(m^2q).
\]

We shall represent the two sides of \eqref{eq:first-stage} by
families of vertical segments and apply Observation~\ref{obs:cut}.

\begin{definition}\label{def:represents}
Let $\varphi$ be a function from $(0,\infty)$ to the non-negative
integers. A family $(h_i)_{i\in I}$ of non-negative numbers
\emph{represents} $\varphi$ if, for every $q>0$,
\[
                     \varphi(q)=|\{i\in I:h_i\ge q\}|.
\]
\end{definition}

As in the proof of Observation~\ref{obs:cut}, we think of the numbers
$h_i$ as the heights of vertical segments which start on the $x$-axis.
Then the family represents $\varphi$ if, for every $q>0$, exactly
$\varphi(q)$ of the segments meet the line $y=q$.

\begin{observation}\label{obs:scale}
Suppose that a family $(h_i)_{i\in I}$ represents $\varphi$, and let
$a>0$.
\begin{enumerate}[label=\textup{(\arabic*)}]
\item The family $(h_i/a)_{i\in I}$ represents $q\mapsto\varphi(aq)$,
and the family $(ah_i)_{i\in I}$ represents $q\mapsto\varphi(q/a)$.
\item For every positive integer $l$, taking $l$ copies of the family
gives a family which represents $q\mapsto l\,\varphi(q)$.
\end{enumerate}
\end{observation}

\begin{proof}
The first assertion follows from
\[
       h_i/a\ge q\ \Longleftrightarrow\ h_i\ge aq,\qquad
       ah_i\ge q\ \Longleftrightarrow\ h_i\ge q/a.
\]
For the second, each segment meeting the line $y=q$ is counted
$l$ times.
\end{proof}

\begin{proof}[Proof of Proposition~\ref{prop:hall}]
\emph{The segments representing $f$ and $f_B$.}
Recall that in Section~\ref{sec:choose-labellings} we chose labellings
by induction.
At step $k$ we gave each new labelling height $1/k$. For $q>0$,
\[
 V_q=\operatorname{span}\{p:p\text{ was chosen and }h(p)\ge q\},
 \qquad f(q)=\dim V_q,\qquad f_B(q)=\dim\rho_B(V_q).
\]

At step $k$ draw one red segment of height $1/k$ for each labelling
chosen at that step. Since all the chosen labellings are linearly
independent, the red segments represent $f$.

For the blue segments we count the increase in the dimension of
the space of colourings on $B$ at each step. Put $b_0=0$ and
\[
                  b_k=\dim\rho_B(V_{1/k})\qquad(k\ge1).
\]
At step $k$ draw $b_k-b_{k-1}$ blue segments of height $1/k$.
This number is nonnegative, since the spaces $V_{1/k}$ are increasing
with $k$. If $1/(k+1)<q\le1/k$, the number of blue segments meeting
the line $y=q$ is
\[
             \sum_{i=1}^k(b_i-b_{i-1})=b_k
                         =\dim\rho_B(V_q)=f_B(q).
\]
For $q>1$ both the count and $f_B(q)$ are zero. Thus the blue
segments represent $f_B$. Both families are finite, since we chose
at most $|Z|$ labellings.

\emph{The two sides of \eqref{eq:first-stage}.}
We now draw two new families of segments, one to the left of
the $y$-axis and one to its right. All segments start on the
$x$-axis. The table gives the segments to be drawn for each
original red or blue segment of height $h$.
\[
\begin{array}{lcc}
\toprule
\text{Original segment} & \text{Left} & \text{Right}\\
\midrule
\text{Red}
  &m\text{ of height }h/m
  &\begin{array}{c}\text{one of height }h\text{ and}\\
   \text{one of height }h\omega(T)\text{ for each test }T\end{array}\\[4pt]
\text{Blue}
  &M\text{ of height }h/(mM)
  &m\text{ of height }h/m^2\\
\bottomrule
\end{array}
\]
By Observation~\ref{obs:scale}, the numbers of segments meeting $y=q$
are as follows.
\[
\begin{array}{lcc}
\toprule
 &\text{Left}&\text{Right}\\
\midrule
\text{From the red segments}&m f(mq)&
                 f(q)+\displaystyle\sum_T f(q/\omega(T))\\[3pt]
\text{From the blue segments}&M f_B(mMq)&m f_B(m^2q)\\
\bottomrule
\end{array}
\]
For each $q>0$ the sum over the tests has only finitely many nonzero
terms, since $f(t)=0$ for $t>1$ and \eqref{eq:total} implies that
only finitely many tests have weight at least $q$.

\emph{Comparison for one red segment.}
Fix an original red segment of height $h$. We compare the sums of
the $r$-powers of the heights of the segments in the first row
of the first table. On the left the sum is
\[
                     m(h/m)^r=h^r m^{1-r}.
\]
On the right it is
\[
             h^r+\sum_T(h\omega(T))^r
                    =h^r\left(1+\sum_T\omega(T)^r\right).
\]
Both sums have the same positive factor $h^r$. After cancelling
it, the assertion that the sum on the left is strictly greater
than the sum on the right is precisely our hypothesis \eqref{eq:total},
\[
                         m^{1-r}>1+\sum_T\omega(T)^r.
\]

\emph{Comparison for one blue segment.}
For an original blue segment of height $h$, the corresponding sums
on the left and on the right satisfy
\[
 M\left(\frac h{mM}\right)^r
      =(h/m)^r M^{1-r}
      \ \ge\ (h/m)^r m^{1-r}
      =m\left(\frac h{m^2}\right)^r,
\]
since $M\ge m$ and $0<r<1$.

\emph{Choosing $q$.}
There is at least one red segment, since we chose $e$ at step $1$.
Let $(a_i)_{i\in I}$ and $(c_j)_{j\in J'}$ be the heights of the
new segments on the left and on the right, respectively. Adding
the preceding inequalities over all the original segments gives
\[
                     \sum_{i\in I}a_i^r>\sum_{j\in J'}c_j^r.
\]
The family on the left is finite and the one on the right is at
most countable. Hence, by Observation~\ref{obs:cut}\ref{cut:powers},
for some $q$ among the $a_i$ the line $y=q$ meets
more segments on the left than on the right. In particular,
$0<q\le1/m$. By the second table, this is \eqref{eq:first-stage}.

For this $q$, the invariant subspace $H$ constructed in
Section~\ref{sec:choose-H}
satisfies \eqref{eq:surplus}. Since this holds for every pair of
finite subsets $A,B$ of $G$ which are not both empty,
Lemma~\ref{lem:from-rank} gives Hall's inequality.
\end{proof}

\begin{corollary}\label{cor:upper}
Under the assumption of Proposition~\ref{prop:hall}, $(D_1,D_2)$ is a
paradoxical pair for $G$. In particular $G$ is not amenable, and
$\T(G)\le|D_1|+|D_2|\le m+M+2=n$.
\end{corollary}

\begin{proof}
This follows from Proposition~\ref{prop:hall} and
Proposition~\ref{prop:pairs}\ref{pp1}.
\end{proof}

\subsection{Proof of Theorems \ref{thm:all} and \ref{thm:main}}

Let $n\ge6$, and let $G_n$ be the group $G$ of Section~\ref{sec:tree}, for
some sequence $F_1,F_2,\dots$, with $N$ chosen by Lemma~\ref{lem:theta}. By Corollary~\ref{cor:upper},
$G_n$ is not amenable and $\T(G_n)\le n$, and by
Corollary~\ref{cor:lower}, $\T(G_n)\ge n$. The group $G_n$ is finitely generated by
Definition~\ref{def:G}, and by Lemma~\ref{lem:G} the order of each of its
elements is a power of $2$ and it is residually a finite $2$-group. By
Lemma~\ref{lem:finite}\ref{fin1}, every $m-1$ elements of $G_n$ generate a
finite subgroup, which is a finite $2$-group, and
$m-1=\lfloor n/2\rfloor-2$. This proves Theorem~\ref{thm:main}.
Theorem~\ref{thm:all} follows, since a non-abelian free group has Tarski
number $4$ and there is a finitely generated group with Tarski number $5$
\cite[Theorem~B.2(2)]{EGS}.

\begin{remark}\label{rem:torsion-free}
The groups $G_n$ are torsion groups, but every integer $n\ge4$ is also the
Tarski number of a finitely generated torsion-free group. Indeed, let $G$
be a finitely generated group with $\T(G)=n$, and write $G=F/R$, where $F$
is a free group of finite rank and $R$ is a normal subgroup of $F$. The
group $F/[R,R]$ is torsion-free (see \cite{Hi} and
\cite[Lemma~4.1]{GKO}). It is an extension of the abelian group $R/[R,R]$
by $F/R$, so $\T(F/[R,R])=\T(F/R)=n$ by \cite[Theorem~1(c)]{EGS}.
\end{remark}

\section{Further work}\label{sec:further}

In forthcoming work we show that for all integers $n\ge4$ and
$2\le h\le\lfloor n/2\rfloor$ there is a finitely generated group with
Tarski number $n$ and Tarski half number $h$. These are all the possible
pairs. Moreover, if $h<\lfloor n/2\rfloor$, then for every integer $B$ the
group can be chosen so that every paradoxical decomposition with fewer
than $\lfloor n/2\rfloor$ pieces on one side has more than $B$ pieces in total. For
example, there is a group which has a paradoxical decomposition with four
pieces on each side and a paradoxical decomposition with three pieces on
one side, but in which every paradoxical decomposition with three pieces
on one side has more than a million pieces on the other side.

The pieces of a paradoxical decomposition are arbitrary sets, and one can
ask how many pieces are needed if the pieces have to be computable. Let
$G$ be a group with a fixed finite generating set. A subset $P$ of $G$ is
\emph{decidable} if there is an algorithm which decides whether a given
word in the generators and their inverses represents an element of $P$. We show that the
least number of pieces in a paradoxical decomposition with decidable
pieces can be any integer which is at least the Tarski number, and that
there may be no such decomposition at all. That is, for all integers
$4\le n\le t$ there is a finitely generated recursively presented group
with Tarski number $n$ in which this number is $t$. Moreover, for every
$n\ge4$ there is a finitely generated recursively presented group with
Tarski number $n$ which has no paradoxical decomposition with decidable
pieces. For example, there is a group which has a paradoxical
decomposition with four pieces, but has no paradoxical decomposition,
with any number of pieces, in which all the pieces are decidable.

\end{document}